\documentclass[11pt,letterpaper]{amsart}
\usepackage[margin=1in]{geometry}
\usepackage[T1]{fontenc}
\usepackage{lmodern,microtype,amssymb,booktabs,mathtools}
\usepackage{tikz}
\usepackage{hyperref}
\input{glyphtounicode}
\hypersetup{pdftitle={Universality thresholds in random graphs via polynomial transfer},
  pdfkeywords={Random graphs, universality, expectation thresholds, graph factors}}
\allowdisplaybreaks[1]
\newtheorem{theorem}{Theorem}[section]
\newtheorem{lemma}[theorem]{Lemma}
\newtheorem{proposition}[theorem]{Proposition}
\newtheorem{corollary}[theorem]{Corollary}
\numberwithin{equation}{section}
\newcommand{\cH}{\mathcal H}
\newcommand{\cF}{\mathcal F}
\newcommand{\pE}{p_{\mathrm E}}
\newcommand{\EE}{\mathbb E}
\newcommand{\Prb}{\mathbb P}
\newcommand{\aut}{\operatorname{aut}}
\newcommand{\emb}{\operatorname{emb}}
\newcommand{\ee}{\mathrm e}
\newcommand{\DD}{\mathcal D}
\newcommand{\wt}{\varpi}
\title{Universality thresholds in random graphs\\ via polynomial transfer}
\begin{document}

\author{Jie Han}
\author{Feihao Zhan}
\address{School of Mathematics and Statistics and Center of Applied Mathematics, Beijing Institute of Technology, Beijing, China, 100081. 
Email: {\tt \{han.jie|feihao.zhan\}@bit.edu.cn}.}

\begin{abstract}
How large must $p$ be for one random graph $G(n,p)$ to contain every
member of a family $\mathcal H$? For a graph $H$ on at most $n$ vertices,
let $q_n(H)$ be the least $p$ for which every subgraph of $H$ has
expected copy count at least $1/2$. If the maximum degrees are at most
$D$, we bound the median threshold for universality by
$C_D\max_{H\in\mathcal H}\{q_n(H)\log(2+e(H))\}$.
For monotone classes of bounded degree closed under adjoining
isolated vertices, we determine the exponent of $n$ in the universality
threshold. If the supremum of the $1$-densities of graphs that can be
repeated arbitrarily often exceeds the supremum of the ordinary
densities, we also determine the exponent of $\log n$.
In particular, the threshold for all spanning graphs of maximum degree
at most $D$ has the order of the $K_{D+1}$-factor threshold. For planar
graphs of maximum degree at most a fixed $D\ge6$ the order is $n^{-1/3}$.
We expand embedding counts in centred edge indicators and prove a
single estimate on the host that makes all these counts positive.


\end{abstract}
\maketitle
\thispagestyle{plain}

\section{Introduction}\label{intro}
A central question in random graph theory is to determine which
graphs occur as subgraphs of $G(n,p)$. The problem is particularly
delicate for spanning targets: an embedding must use every vertex of
the host, and local obstructions can prevent it even when the expected
number of copies of the target is large. Classical milestones include
P\'osa's theorem~\cite{Posa} that the threshold for Hamiltonicity has order $(\log n)/n$, Johansson,~Kahn and Vu's theorem~\cite{JKV} that the threshold for a
$K_{D+1}$-factor is
\[
 p_D=n^{-2/(D+1)}(\log n)^{1/\binom{D+1}{2}},
\]
and Montgomery's theorem~\cite{Montgomery} on spanning trees.

A graph $G$ is \emph{universal} for a family $\cH$ if it contains a
copy of every $H\in\cH$. Thus, universality asks for one random host
that works simultaneously for all targets in the family, rather than
for a single prescribed graph. This distinction is substantial: even
when every individual target appears with high probability, the
failure probabilities may not be small enough to take a union bound
over all bounded-degree graphs.

The first random-graph universality results for bounded-degree graphs
were obtained by Alon, Capalbo, Kohayakawa, R\"odl, Ruci\'nski and
Szemer\'edi~\cite{AlonCapalbo}, building on an embedding approach of Alon and F\"uredi~\cite{AlonFuredi}.
In particular, for every fixed $D$ and $\varepsilon>0$, they showed
that if
$p\gg ((\log n)/n)^{1/D}$, then with high probability $G(n,p)$
contains every graph of maximum degree at most $D$ with at most
$(1-\varepsilon)n$ vertices. Dellamonica, Kohayakawa, R\"odl and
Ruci\'nski~\cite{Dellamonica2008,Dellamonica2015} subsequently extended this line of work to spanning
targets and improved the bounds. Further improvements~\cite{ConlonEtAl,FN} gave
the exponent $1/(D-1)+o(1)$ for almost-spanning universality and
$1/(D-1/2)+o(1)$ for spanning universality. These embedding methods encounter a natural
barrier at the exponent $1/(D-1)$.

Some important special cases require different ideas. Montgomery's
work~\cite{Montgomery} gave a major advance for bounded-degree spanning trees, and Cohen Antonir, Lichev and Zhukovskii~\cite{CohenAntonir} recently established the sharp
order $(\log n)/n$ by a linking-system method. Ferber, Kronenberg and Luh~\cite{FKL} settled
the case $D=2$, using the threshold for triangle factors, and
conjectured that the same clique-factor scale $p_D$ is correct for
every fixed $D$. Indeed, when $D+1$ divides $n$, every
universal graph for all $n$-vertex graphs of maximum degree at most
$D$ must contain a $K_{D+1}$-factor. This makes $p_D$ the natural
benchmark for bounded-degree spanning universality.

\subsection{An expectation bound for universality}
In this paper we consider finite simple graphs with maximum degree $D$.
We count ordinary, unlabelled copies of a given graph $F$,
and write $v(F)$, $e(F)$ and $\aut(F)$ for its numbers of vertices,
edges and automorphisms. Put $(n)_b=n!/(n-b)!$.
For $v(J)\le n$, the graph $J$ has $(n)_{v(J)}p^{e(J)}/\aut(J)$ expected copies in
$G(n,p)$. Thus the least $p$ at which every subgraph of $H$ has
expected count at least $1/2$ is the \emph{graphic expectation threshold}
$q_n(H)$ given by
\begin{equation}\label{graphic}
 q_n(H)=\max_{\substack{J\subseteq H\\e(J)>0}}
       \left(\frac{\aut(J)}{2(n)_{v(J)}}\right)^{1/e(J)} ,
 \qquad \pE(\cH,n)=\max_{H\in\cH}q_n(H).
\end{equation}

We take empty maximum to be zero. 
By adding isolated vertices if necessary, we may assume all our target graphs have order $n$.
Disconnected tests matter because $a$ identical components can be
permuted in $a!$ ways.

Let $p_c(\cH,n)$ be the least $p$ giving probability at least $1/2$
of universality. All logarithms are natural.
The following is our main result, which establish a universality version of the second Kahn--Kalai conjecture for bounded degree graph families.

\begin{theorem}[Universality version of the second Kahn--Kalai conjecture]\label{main}
For every integer $D\ge1$ there is $C_D$ such that for all $n$ and every
family $\cH$ of graphs on at most $n$ vertices of maximum degree at most $D$,
\begin{equation}\label{eq:individual}
 \pE(\cH,n)\le p_c(\cH,n)
 \le C_D\max_{H\in\cH}\big\{q_n(H)\log(2+e(H))\big\}.
\end{equation}
Moreover, for each $A>0$ and $n\ge2$, the graph $G(n,p)$ is
$\cH$-universal with probability at least $1-n^{-A}$ whenever
$p\ge C_{D,A}\pE(\cH,n)\log n$.
\end{theorem}

The lower bound follows from Markov's inequality applied to a
graph maximising the expectation threshold. In the upper bound the expectation threshold and the logarithm
are evaluated on the same target.  In particular, if
$p_{\rm one}=\max_{H\in\cH}p_c(\{H\},n)$ and $n\ge2$, then
\[
 p_{\rm one}\le p_c(\cH,n)\le C'_D p_{\rm one}\log n .
\]
Indeed, simultaneous containment implies each individual event, and
$q_n(H)\le p_c(\{H\},n)$ by the same first-moment test. The logarithmic
loss relative to the graphic test can already occur for a single target.

\subsection{Monotone classes}\label{sec:monotone}
Our next main result determines the exponent of $n$ for a monotone
class. Under a density gap it also identifies which graph determines
the power of $\log n$.

Let $\mathcal A$ be a class of graphs closed under isomorphisms,
taking subgraphs and adjoining isolated vertices. Assume that
$\mathcal A$ contains a graph with an edge and has bounded maximum
degree. Write $\mathcal A_n$ for its $n$-vertex members.
For $v(F)\ge2$ put $d_1(F)=e(F)/(v(F)-1)$. Call a connected graph
$F$ with an edge \emph{repeatable} if the disjoint union $jF$ of
$j$ copies of $F$ belongs to $\mathcal A$ for every $j\ge1$. Define
\[
 m_*=m_*(\mathcal A)=\sup_{\substack{F\in\mathcal A\\v(F)>0}}\frac{e(F)}{v(F)},
 \qquad \lambda=\lambda(\mathcal A)=\sup_{F\text{ repeatable}}d_1(F),\qquad
 \kappa=\kappa(\mathcal{A})=\max\{m_*,\lambda\}.
\]
We take $\lambda=0$ if no graph is repeatable. A single copy of $F$
tests its ordinary density, while linearly many disjoint copies
test its $1$-density. We say that an event holds \emph{with high
probability} if its probability tends to one as $n\to\infty$.

\begin{corollary}[The density gap]\label{mono}
For every such class,
\begin{equation}\label{exponent}
             p_c(\mathcal A_n,n)=n^{-1/\kappa+o(1)} .
\end{equation}
If $\lambda>m_*$, the supremum defining $\lambda$ is attained. Let $h$
be the minimum number of edges of a repeatable graph attaining it. Then
\begin{equation}\label{monoexact}
 p_c(\mathcal A_n,n)=\Theta_{\mathcal A}
       \left(n^{-1/\lambda}(\log n)^{1/h}\right).
\end{equation}
At a sufficiently small constant multiple of this scale universality
fails with high probability. For every $A>0$ a sufficiently large
constant multiple gives success probability at least $1-n^{-A}$.
\end{corollary}

We prove Theorem~\ref{main} and Corollary~\ref{mono} in
Section~\ref{sec:mainest}. The two applications below are proved in
Section~\ref{sec:concluding}.

\subsection{Spanning graphs}
Every connected graph with an edge in either of the following
classes is repeatable. Corollary~\ref{mono} gives the threshold order
except for planar graphs with $D\ge6$, where $m_*=\lambda=3$.

For each fixed $A>0$, a sufficiently large constant multiple of the
stated scale gives success probability at least $1-n^{-A}$ for all
large $n$. A sufficiently small constant multiple gives failure with
high probability. We do not determine the leading constants.

Let $\mathcal H_D(n)$ consist of all graphs on $n$ vertices of maximum
degree at most $D$.
\begin{corollary}[$D$-universality]\label{degree}
For each fixed $D\ge1$,
\[
 p_c(\mathcal H_D(n),n)
   =\Theta_D\!\left(n^{-2/(D+1)}
              (\log n)^{1/\binom{D+1}{2}}\right).
\]
\end{corollary}
This is the scale of a $K_{D+1}$-factor. The assertion applies to
all sufficiently large orders, including those not divisible by $D+1$.
For $D=1$ it gives the matching obstruction and shows that
the logarithmic loss in Theorem~\ref{main} is necessary in general.

Let $\mathcal P_D(n)$ be the planar members of $\mathcal H_D(n)$.
Up to degree three the clique obstruction is planar. At degrees four
and five the octahedron and the icosahedron take its place.

\begin{corollary}[Bounded-degree planar graphs]\label{planar}
For each fixed $D\ge2$, put $b_D=\max\{6-D,0\}/(6D)$. Then
\[
 p_c(\mathcal P_D(n),n)
   =\Theta_D\!\left(n^{-1/3-b_D}(\log n)^{b_D}\right).
\]
\end{corollary}

\begin{center}
\begin{tabular}{ccl}
\toprule
$D$ & Threshold order for $\mathcal P_D(n)$ & Witness for the lower bound\\
\midrule
$2$ & $n^{-2/3}(\log n)^{1/3}$ & Disjoint triangles\\
$3$ & $n^{-1/2}(\log n)^{1/6}$ & Disjoint tetrahedra\\
$4$ & $n^{-5/12}(\log n)^{1/12}$ & Disjoint octahedra\\
$5$ & $n^{-11/30}(\log n)^{1/30}$ & Disjoint icosahedra\\
$D\ge6$ & $n^{-1/3}$ & Third power of a path\\
\bottomrule
\end{tabular}
\end{center}

For $D\ge6$ a sequence of larger and larger triangulations replaces
the fixed obstruction. This explains why the last row needs a
different proof.

\subsection{Proof strategy}\label{sec:proof-idea}
The main difficulty is to make all embedding counts positive on one
event of high probability. We expand a normalized embedding count in
the centred edge variables
$Y_e=\mathbf 1_{\{e\in G\}}/p-1$. Each term is indexed by a selected
subgraph of the target. Decomposing that subgraph into connected
components leads us to a single polynomial of the host graph whose
terms encode vertex-disjoint collections of connected copies. The
appropriate derivatives of this polynomial recover the terms in the
embedding expansion.

The polynomial transfer method gives a zero-free region for this
host polynomial with high probability. Its logarithmic derivatives
then control the total contribution of groups of overlapping
components through a fixed target vertex. A vertex-deletion argument
turns these local estimates into positivity of every embedding count,
simultaneously for the whole family. The zero-free region is obtained
by a high-moment argument that uses the cancellation from centring;
the resulting criterion has two main inputs, the number of connected
types and the number of disjoint packings of each profile. For
applications involving dense subgraphs, we also allow such subgraphs
to serve as independent coordinates and couple this model back to the
ordinary random graph. This is what permits the same framework to
handle both the clique-factor obstruction and more general density
conditions.

\subsection{Related work}
Kahn and Kalai~\cite{KK} proposed two expectation bounds. The
general conjecture, proved by Park and Pham~\cite{PP}, optimises over
covers of an increasing family. The graph conjecture uses only the tests
in \eqref{graphic}. For a single target $H$ without isolates and with
$h\ge1$ edges, Dubroff, Kahn and Park~\cite[Theorem~1.2]{DKP} obtained
$O(q_n(H)\log v(H)\log^2 n)$. Tran's spread estimate
\cite[Theorem~1.2]{Tran} gives $O_D(q_n(H)\log(2h))$ for bounded degree.
The OpenAI preprint~\cite{OAI} gives this last bound with an absolute
constant for general graphs. Using expected count one instead of
$1/2$ changes the parameter by at most a factor of two. 

Johansson, Kahn and Vu~\cite{JKV}
determined the order of the factor threshold for strictly
$1$-balanced graphs, including cliques, on divisible orders.
Ferber, Kronenberg and Luh~\cite{FKL} proved the degree-two case of
Corollary~\ref{degree} and conjectured the clique-factor scale in
general. Ferber and Nenadov~\cite{FN} obtained a sufficient probability
$n^{-1/(D-1/2)+o(1)}$ for $D\ge3$.

Very recently, Campos, Morris, Morris and Riordan~\cite{CMMR} proved
universality at $n^{-1/\rho+\epsilon}$ for fixed $D\ge\rho\ge1$ and
$\epsilon>0$ under the maximum degree bound $D$ and the $2$-density
bound $e(J)-1\le\rho(v(J)-2)$ for all subgraphs of order at least
three. Their Corollary~5.5 gives $n^{-1/3+\epsilon}$ for bounded-degree
planar graphs. Corollary~\ref{one} in Section~\ref{sec:concluding}
proves their Conjecture~5.1 with a single logarithm in place of
$n^\epsilon$.

\subsection{Organisation of the paper.}
Section~\ref{sec:partition} illustrates logarithmic derivatives and
vertex deletion with a matching count. Section~\ref{sec:ptc} introduces
the polynomial transfer method and states the criterion.
Section~\ref{sec:mainest} applies the criterion first to ordinary edges
and then to whole copies of certain dense subgraphs.
Section~\ref{sec:ptc-proof} proves the criterion and can be read
directly after Section~\ref{sec:ptc}. Section~\ref{sec:concluding}
contains the proofs of Corollaries~\ref{degree} and~\ref{planar},
further applications and two open questions.

\section{Partition functions and their zeros}\label{sec:partition}

A weighted count of disjoint objects is an example of a \emph{partition
function} in statistical mechanics. A matching count illustrates how
logarithmic derivatives measure overlaps and how zeros control these
derivatives. The proof of polynomial transfer is self-contained.

\subsection{Choosing two disjoint edges}\label{sec:toytransfer}
It is instructive to consider the following counting problem for a
graph $G$. In how many ways can we choose two vertex-disjoint edges
and colour one red and the other blue?

Compare a path on four vertices with a star on four vertices. Each
offers $3^2=9$ ordered choices if we allow the two edges to meet or
even coincide. On the path only the two end edges work, in either
order. On the star no pair works.

Give each edge $e$ a weight $w_e$ and form the matching partition function
\begin{equation}\label{eq:matchingZ}
 Z_G(z)=\sum_{M\ {\rm matching\ in}\ G}z^{|M|}\prod_{e\in M}w_e .
\end{equation}
The empty matching contributes one. With unit weights the coefficient
of $z^j$ counts matchings of size $j$. In our two examples,
\[
 Z_{P_4}(z)=1+3z+z^2,\qquad Z_{K_{1,3}}(z)=1+3z .
\]
In general $Z_G'(0)$ is the sum of the edge weights. The second
derivative $Z_G''(0)$ counts disjoint red--blue pairs with weight
$w_e w_f$, since differentiating $z^2$ twice supplies the two orders.
Squaring $Z_G'(0)$ counts \emph{all} ordered pairs. Since $Z_G(0)=1$, differentiating
$(\log Z_G)'=Z_G'/Z_G$ at zero gives
\begin{equation}\label{poly:match}
 \left(\frac{Z_G'}{Z_G}\right)'(0)
   = Z_G''(0)-Z_G'(0)^2
   =-\sum_{\substack{(e,f)\in E(G)^2\\e\cap f\ne\varnothing}} w_e w_f .
\end{equation}
For unit weights we recover the seven forbidden choices on the path
and the nine on the star, each with a minus sign.

Why does the logarithm single out overlaps? Treat the edge weights as
variables. If the edges in a monomial form a disconnected graph, set
all other weights to zero. The matching sum factors over the components,
so its logarithm has no such mixed term. The same reasoning applies
when the objects being packed are larger graphs, often called
\emph{polymers} in statistical mechanics. This is the combinatorial
basis of the cluster expansion \cite{FP,KP}.

\subsection{Why locate the zeros?}\label{sec:zeros}
For unit weights, a theorem of Heilmann and Lieb~\cite{HL} on the
monomer--dimer model gives real negative zeros. The edge weights in
our application have both signs. The following estimate works even
for complex weights.

Write $\zeta_1,\ldots,\zeta_d$ for the zeros of $Z_G$, counted with
multiplicity. Since $Z_G(0)=1$, we have
$Z_G(z)=\prod_i(1-z/\zeta_i)$. If $|\zeta_i|\ge R>0$ for every $i$,
each zero is at distance at least $R/2$ from any point of the disc
$|z|\le R/2$. Hence
\[
 \frac{Z_G'(z)}{Z_G(z)}=\sum_{i=1}^d\frac{1}{z-\zeta_i},
 \qquad
 \left|\frac{Z_G'(z)}{Z_G(z)}\right|\le\frac{2d}{R}
 \quad\text{for }|z|\le R/2 .
\]
Differentiating at zero gives $-\sum_i\zeta_i^{-2}$, so the overlap
correction in \eqref{poly:match} has modulus at most $d/R^2$.
For $k$ disjoint copies of the three-edge star with unit weights,
$Z_G(z)=(1+3z)^k$. Taking $R=1/3$ gives the exact bound $9k$,
nine forbidden pairs per star. Section~\ref{sec:target} applies the
$2d/R$ estimate to one variable at a time.

\subsection{Deletion at one vertex}\label{sec:deletion}
How can we establish a zero-free region in the first place? For
matchings a short induction suffices. A matching either avoids $v$
or uses a unique edge $uv$. Thus
\[
 Z_G(z)=Z_{G-v}(z)+z\sum_{u\sim v}w_{uv}Z_{G-\{u,v\}}(z).
\]
Suppose $\sum_{u\sim v}|zw_{uv}|\le1/4$ at every vertex $v$. We claim
that $Z_G(z)\ne0$ and that for each $v$,
\[
 \left|\frac{Z_G(z)}{Z_{G-v}(z)}-1\right|\le\frac12 .
\]
Start with $Z_\varnothing=1$. The hypothesis is inherited by $G-v$.
By induction $Z_{G-v}(z)\ne0$ and for each neighbour $u$ of $v$,
\[
 \left|\frac{Z_{G-v}(z)}{Z_{G-\{u,v\}}(z)}\right|\ge\frac12 .
\]
Thus, when we divide the recurrence by $Z_{G-v}(z)$, each term
in the sum has modulus at most $2|zw_{uv}|$. Summing gives the
claimed bound and hence $Z_G(z)\ne0$.
For real weights and real $z$ the ratios are positive, so multiplying
them along a sequence of deletions gives $Z_G(z)\ge2^{-v(G)}$.

This is a simple instance of Dobrushin's ratio argument
\cite{Dob,ScSo}. For example, with unit weights and maximum degree
$\Delta\ge1$ it gives a zero-free disc $|z|\le1/(4\Delta)$.

\smallskip\noindent\emph{Where these ideas enter polynomial transfer.}
The deletion argument above takes absolute values of individual
edge weights. For a random host this would lose the cancellation
from centring. We first exploit that cancellation in a moment
calculation to obtain a zero-free region for one polynomial of the
host. Bounds on its logarithmic derivatives then control the total
weight of groups of components through each target vertex. Deletion
turns these local bounds into positivity for every target
(Section~\ref{sec:target}). The ratio argument also enters the moment
calculation, applied there to groups of overlapping copies
(Section~\ref{sec:overlap}).

\subsection{Previous applications in combinatorics}
For background see Perkins~\cite{Perkins} on statistical mechanics
in combinatorics and Patel and Regts~\cite{PR} on zero-free regions
in approximate counting.

\smallskip\noindent\emph{The Lov\'asz local lemma.}
Scott and Sokal~\cite{ScSo} expressed Shearer's criterion~\cite{Shearer}
for avoiding bad events in terms of zeros of the independent-set
polynomial of the dependency graph, the partition function of the
hard-core model. Bissacot, Fern\'andez, Procacci and Scoppola~\cite{BFPS}
used the cluster expansion to strengthen the local lemma. For example,
if each symbol in an $n\times n$ array occurs at most $27(n-1)/256$
times, one can find a Latin transversal, a choice of $n$ entries in
distinct rows and columns with all symbols distinct.

\smallskip\noindent\emph{Colourings.}
The zero-temperature antiferromagnetic Potts partition function counts
proper $q$-colourings. In inclusion--exclusion over monochromatic edges,
a connected component on $s$ vertices forces a common colour. This
leaves $q$ choices for its vertices out of $q^s$, a factor $q^{1-s}$. Sokal~\cite{Sokal} grouped the terms by components
to bound the moduli of chromatic roots by $8\Delta$, where $\Delta$
is the maximum degree. Fern\'andez and Procacci~\cite{FPchrom}
improved this bound.

\smallskip\noindent\emph{Independent sets in the cube.}
Fixing the occupied odd vertices $S$ in the $d$-cube leaves
$2^{m-|N(S)|}$ choices on the even side, where $m=2^{d-1}$. Join
vertices of $S$ at distance two. The components $C$ have disjoint
neighbourhoods, so their weights $2^{-|N(C)|}$ multiply. Singletons
have total weight $m2^{-d}=1/2$, suggesting the factor $\ee^{1/2}$ in
the asymptotic count $2\sqrt{\ee}\,2^m$ of Korshunov and
Sapozhenko~\cite{KS}. Jenssen and Perkins~\cite{JP} combined
containers with the cluster expansion to obtain further terms.

\section{A polynomial transfer criterion}\label{sec:ptc}

\subsection{The polynomial transfer method}\label{sec:method}
To prove universality we need all the embedding counts to be positive
on the same event. We first explain how to express these counts in
terms of one polynomial of the host. The target specifies the
derivatives to take.

\smallskip\noindent\textit{Expanding the embedding count.}
Let $G=G(n,p)$ with $p>0$, pad $H$ to order $n$ and write
$\emb(H,G)$ for the number of bijections from $V(H)$ to $[n]$
that preserve every edge of $H$. Put
$Y_e=\mathbf1_{\{e\in G\}}/p-1$. For a uniform bijection $\pi$,
\[
 \frac{\emb(H,G)}{n!\,p^{e(H)}}
  =\EE_\pi\prod_{e\in E(H)}(1+Y_{\pi e})
  =\sum_{J\subseteq E(H)}\EE_\pi\prod_{e\in J}Y_{\pi e}.
\]
The average is over $\pi$ alone. Each summand depends only on the
isomorphism type of the selected edges, with isolated vertices removed.
Up to normalisation these are Janson's orthogonal graph factors
\cite{Janson,SS}. Distinct host edge sets give orthogonal monomials
because an edge in their symmetric difference occurs just once.

\smallskip\noindent\textit{Recording disjoint copies.}
For two disjoint target edges we need the weighted sum over disjoint
pairs from Section~\ref{sec:toytransfer}, now with weights $Y_e$ on
all edges of $K_n$. To handle every possible set $J$ at once, we
extend the matching sum to packings of connected graphs.

Choose one representative $F$ of each connected subgraph type with
an edge occurring in the family. Give it a variable $z_F$ and, for
each injection $\phi:V(F)\hookrightarrow[n]$, put
$Y_{\phi F}=\prod_{e\in E(F)}Y_{\phi e}$. Consider
\[
 \widehat Q(z)=\sum_{\mathcal P}
    \prod_{(F,\phi)\in\mathcal P}
         \frac{z_F Y_{\phi F}}{n^{v(F)}},
\]
where $\mathcal P$ ranges over unordered collections of copies with
pairwise disjoint vertex images, including the empty collection.
Different injections are counted separately. For $J\subseteq E(H)$
let $V(J)$ be the set of endpoints of its edges and put $b(J)=|V(J)|$.
If $(V(J),J)$ has $a_F$ components of type $F$, write
$\partial_J=\prod_F(\partial/\partial z_F)^{a_F}$. We claim that
\[
 n^{b(J)}\partial_J\widehat Q(0)
   =\sum_{\psi:V(J)\hookrightarrow[n]}\prod_{e\in J}Y_{\psi e}.
\]
Indeed, fix an isomorphism from each component to its representative.
At zero only packings with exactly $a_F$ copies of each type $F$
contribute. The factor $a_F!$ from differentiation counts the ways
to assign these copies to the corresponding components. Their images
are disjoint, so the assigned injections combine to give $\psi$.
Conversely, restricting $\psi$ to the components recovers the packing
and the assignment uniquely.

Each $\psi$ extends to $(n-b(J))!$ bijections. Averaging over $\pi$
in the expansion above therefore gives
\[
 \frac{\emb(H,G)}{n!\,p^{e(H)}}
 =\sum_{J\subseteq E(H)}
       \frac{n^{b(J)}}{(n)_{b(J)}}\,\partial_J\widehat Q(0).
\]
For instance, for $H=2K_2$ padded with isolates, the right side is
\[
 1+2\frac{n^2}{(n)_2}\,\partial_{K_2}\widehat Q(0)
    +\frac{n^4}{(n)_4}\,\partial_{K_2}^2\widehat Q(0).
\]
There are two choices of a single target edge. In the last term
the second derivative assigns an unordered pair of host copies to
the two target edges in both orders. In fact, setting all variables
except $z_{K_2}$ to zero gives exactly
\[
          \widehat Q(z)=Z_{K_n}(2z_{K_2}/n^2)
\]
with $w_e=Y_e$ in \eqref{eq:matchingZ}. The factor two counts the
two injections of $K_2$ onto each host edge.

\smallskip\noindent\textit{One event for the entire family.}
The derivatives can have either sign. To control cancellation we
reweight the packings in $\widehat Q$ and compensate for these
extra factors in the derivative formula. The factors depend on how
many disjoint copies of each smaller graph can occur. For example, triangles
sharing a vertex contribute at most one triangle to a packing.

Let $Q$ denote the resulting polynomial. As in \eqref{poly:match},
logarithmic derivatives account for interactions between components.
Mark one component of type $F$ and write
$\partial_F Q=((\partial_F Q)/Q)Q$. When we differentiate for the
other components, the product rule assigns each derivative to the
quotient or to the last factor $Q$. The components assigned to the
quotient form a group with the marked one. A zero-free region for $Q$
bounds the coefficients of $(\partial_F Q)/Q$ for every $F$. Section~\ref{sec:target} uses
these bounds to show that the total contribution of groups through a
fixed vertex is smaller in absolute value than the sum over groups
avoiding it. Induction on the number of vertices then gives positivity
for every target.

To prove nonvanishing, start with the identity
$Q(z)Q(-z)=1+O(\|z\|^2)$ near the origin. By using more factors
we cancel a longer sequence of low degrees. We then estimate moments
of the remaining coefficients. Since $\EE Y_e=0$, a term vanishes
in expectation if any edge occurs just once. The two tests in
Theorem~\ref{ptc} control the number of types to consider and the
number of ways that copies can overlap.

\subsection{Independent coordinates}
In the graph case, a \emph{type} is an unlabelled connected graph
$F$ with at least one edge. Its \emph{profile} is the pair
$(v(F),e(F))$. For example, a claw and a path on four vertices
are different types of profile $(4,3)$. We count them separately
when estimating the number of coefficients and allow them together
in a packing when estimating overlaps.

In Section~\ref{sec:sharp} we will replace each of several disjoint
dense subgraphs by one random choice. It is convenient to allow these
choices from the outset. On a given triple of vertices a triangle
requires only one possible choice. A path of length two has three
possible choices, according to its middle vertex. In the independent
model each such choice is a separate indicator.

Fix a finite set $\mathcal T$ of coordinate types. A type $a$ has $r_a\ge1$
roles and a fixed permutation group on the roles. A \emph{physical
coordinate} of type $a$ on a vertex set is an injection of the roles
modulo this group, tagged with $a$. Its support is the image of the
injection. The host on $[n]$ includes every such coordinate independently
with probability $p_a$. An ordinary edge has two interchangeable roles.
A unary label has one role. A graph on $r$ roles, with its automorphism
group, gives a coordinate for each physical copy of that graph.

A target specifies distinct coordinates on $n$ vertices, of which at most
$d$ contain any one vertex. An embedding is a bijection into $[n]$
carrying all prescribed coordinates to present coordinates. We work with
a family of such targets. A \emph{selection} is a subset of the prescribed
coordinates on the union of their supports. Write $v(I)$ for the number
of vertices of $I$. Connectivity is taken in the \emph{primal graph},
which makes each support a clique and retains singleton supports.
A \emph{source} is a nonempty connected selection. Isomorphisms preserve
all coordinate data. A physical occurrence is specified by its set of
coordinates, counted once regardless of its labellings.

Let $N\ge3$ be an integer. We assume that in each target at most $C N$
vertices belong to prescribed coordinates, where $C\ge2$ is a fixed
constant. The ambient order $n$ can be much larger than $N$.

Write $\cF$ for the set of all source types occurring in the family,
with one representative for each isomorphism type. A \emph{packing}
is a collection of vertex-disjoint sources. Every selection gives a
unique packing by taking its connected components. Call types of
order at most $\log N$ \emph{small}, and the others \emph{large}.
Write $\cF_{\rm s}$ and $\cF_{\rm l}$ for the two lists.

\subsection{Profiles and the two tests}
The profile of a source $I$ is $s=(b,(c_a)_{a\in\mathcal T})$,
where $b=v(I)$ and $c_a$ counts its coordinates of type $a$. Write
\[
 j(s)=\sum_a c_a,\qquad
 r(s)=\min_{a:c_a>0}r_a,\qquad
 g(s)=\min\{b-r(s),\,j(s)-1\}.
\]
For a selection or target $J$ write $\nu_s(J)$ for the maximum
number of disjoint sources of profile $s$ in $J$. Put
$\nu_s=\max_{H\in\cH}\nu_s(H)$ for the target family $\cH$.
\emph{Different isomorphism types can occur in this packing.}
There are at most $(db+1)^{|\mathcal T|}$ profiles of order $b$.
The number of types can grow much faster.

For each coordinate type $a$ choose a comparison probability
$q_a\in(0,1]$ and a proposed scale $\pi_a\ge q_a$. For a source
$F$ of profile $s$, write
\[
 q(F)=q(s)=\prod_a q_a^{c_a},\qquad
 \pi(F)=\pi(s)=\prod_a\pi_a^{c_a}.
\]
Usually we take $\pi_a=q_a$. Taking $q_a$ smaller reserves some
of the available probability for handling many different types.
This will be useful for ordinary edges alongside blocks.

Two parameters describe the trade-off. The moment used to control
small types has order $2k$. The total number of packings in that
calculation has order $\ell$. The same calculation gives higher
moments for large types, so set
\[
       k_b=\begin{cases} k & b\le\log N,\\
                           \ell & b>\log N .
             \end{cases}
\]

\begin{theorem}[Polynomial transfer criterion]\label{ptc}
Fix $\mathcal T$ with its role data, $d$ and $C$. Let $k$ be a
positive integer and $\ell$ a real number with
$k\le\log N$ and $k\le\ell\le C\log N$.
Suppose the following two tests hold.
\begin{align}
 \sum_{F\in\cF}
   \left(C^{-2v(F)}\frac{q(F)}{\pi(F)}\right)^{k_{v(F)}}
       &\le C, \label{typecheck}\\
 N^{k/\ell}\ell^{\,1+g(s)}\nu_s
       &\le C^b n^b q(s)
          \qquad\text{for every occurring profile }s .
          \label{packcheck}
\end{align}
For every $A>0$ there are $L,n_0,N_0$ depending only on $A$ and
the fixed data such that, if $n\ge n_0$, $N\ge N_0$ and
$p_a\ge\min\{1,L\pi_a\}$ for all $a$, the independent host embeds
every target simultaneously with probability at least $1-N^{-A}$.
The parameters $q_a,\pi_a,k,\ell$ may all depend on $n,N$.
\end{theorem}

\subsection{Using the two tests}\label{sec:tests}
We explain how to check \eqref{typecheck} and \eqref{packcheck}
in the applications.

\smallskip\noindent\textit{Counting types.}
When $\ell=\log N$, one only needs to check \eqref{typecheck}
for small types, allowing an increase of the fixed $C$.
Indeed there are at most $N^{C_1 b}$ types of order $b\le CN$.
Label the vertices and list at most $db$ coordinates, each with at
most $|\mathcal T|(CN)^{r_*}$ choices, where $r_*=\max_a r_a$.
For $b>\log N$ the factor $C^{-2b\ell}$ pays for this entire
count once $C$ is increased in terms of the original bounds.

\smallskip\noindent\textit{Counting placements.}
For ordinary graphs the second test is simply
\[
        N^{k/\ell}\ell^{b-1}\nu_{(b,e)}\le C^b n^b q^e .
\]
Up to a fixed exponential in $b$, the right side counts expected
labelled placements at the comparison probability. On the left,
one factor $\ell$ chooses a packing. Once one overlapping edge is
known, a spanning tree has $b-2$ more vertices to place. In the
general case one shared coordinate is known and each further step
uses a new coordinate and places at least one new vertex. Thus we
need at most $g(s)$ further choices. The factor $N^{k/\ell}$ allows
us to make the failure probability polynomially small.

\subsubsection*{A mixed-arity example}
Suppose that a new object shares a unary coordinate at $x$ with
its parent. It also uses a ternary coordinate on $x,y,z$ shared
with an earlier object. There can be order $\ell$ earlier triples
through $x$, one from each of many packings. The parent fixes $x$
only. Here $b=3$, $j=2$ and $g=1$. Using the largest arity to
calculate the number of free vertices would give zero and lose the
factor $\ell$.

\smallskip\noindent\textit{Choice of parameters.}
We take $N=n$ in the last two rows.
\begin{center}
\begin{tabular}{lccc}
\toprule
Application & $k$ & $\ell$ & $N^{k/\ell}$\\
\midrule
Graphic threshold & $\lceil\log(1+\xi)\rceil$ & $\log N$ & $\ee^k$\\
Edges and blocks & $1$ & $\log n$ & $\ee$\\
Planar endpoint & $1$ & $3/2$ & $n^{2/3}$\\
\bottomrule
\end{tabular}
\end{center}

In the first row $\xi=\min\{\log N,nq\}$, where $q$ is the maximum
in \eqref{eq:packparam}. We verify the two tests for ordinary edges
in Section~\ref{sec:graph-tests}, for edges and blocks in
Section~\ref{sec:sharp}, and for planar graphs in
Section~\ref{sec:planar}.

\section{Proofs of the main results}\label{sec:mainest}
For Theorem~\ref{main} we apply Theorem~\ref{ptc} to ordinary edges.
For the sharp upper bound in Corollary~\ref{mono} we also treat
certain dense subgraphs as single coordinates.

\subsection{Reduction to a common edge bound}\label{sec:reduction}
The auxiliary integer $N$ controls both the number of target edges
and the error probability. The host always has $n$ vertices.

\begin{proposition}\label{scale}
Fix $D\ge1$ and $A>0$. Suppose $N\ge3$ is an integer and every
member of $\cH$ has at most $n$ vertices, maximum degree at most $D$
and at most $DN$ edges. At $p=C_{D,A}\pE(\cH,n)\log N$ the probability
that $G(n,p)$ misses some member of $\cH$ is at most $N^{-A}$.
\end{proposition}

\begin{proof}[Proof of Theorem~\ref{main} from Proposition~\ref{scale}]
If $p<\pE(\cH,n)$, some subgraph of a target has expected copy count
less than $1/2$. By Markov's inequality, the probability of
universality is less than $1/2$. This proves the lower bound.

For the upper bound we may discard edgeless targets. If none remain,
the result is immediate. Put
\[
 B=\max_{H\in\cH}\{q_n(H)\log(2+e(H))\},
 \qquad \cH_h=\{H\in\cH:e(H)=h\}.
\]
For every nonempty $\cH_h$ we have
$\pE(\cH_h,n)\log(h+2)\le B$. Apply Proposition~\ref{scale} to
$\cH_h$ with $N=h+2$ and $A=2$. By monotonicity, at the common
probability $p=\min\{1,C_{D,2}B\}$ the chance of missing any member
of $\cH_h$ is at most $(h+2)^{-2}$. A union bound over edge counts
gives
\[
 \Prb\big(G(n,p)\text{ misses some }H\in\cH\big)
 \le\sum_{h\ge1}\frac1{(h+2)^2}
 <\sum_{h\ge1}\frac1{(h+1)(h+2)}=\frac12 .
\]
This proves \eqref{eq:individual}.

For the final assertion, take $N=n+1$ and apply the proposition once
to the whole family. Indeed, $e(H)\le Dn/2$ for every target,
$\log(n+1)\le2\log n$ for $n\ge2$, and $(n+1)^{-A}\le n^{-A}$.
\end{proof}

\subsection{The two tests for ordinary graphs}\label{sec:graph-tests}
For a connected graph $F$ with an edge, let $\nu_F=\nu_F(\cH)$ be
the largest number of vertex-disjoint copies of $F$ in any one
target. We first express the graphic expectation threshold in
terms of these packing numbers. For graphs of maximum degree at
most $D$ we have
\begin{equation}\label{eq:packparam}
 \pE(\cH,n)\asymp_D
 \max_{\substack{F\ \mathrm{connected},\ e(F)>0\\ \nu_F>0}}
       \left(\frac{\nu_F}{n^{v(F)}}\right)^{1/e(F)} .
\end{equation}
Write $Q_0$ for the maximum and abbreviate $\pE=\pE(\cH,n)$.
Testing $aF$ for $a=\nu_F>0$ gives
$1/2\le(n^{v(F)}\pE^{e(F)})^a/a!$. Since
$a!\ge(a/\ee)^a$, this implies $a\le 2\ee n^{v(F)}\pE^{e(F)}$.
Conversely, a test $J$ without isolates has component multiplicities
$l_F\le\nu_F$ and $\aut(J)=\prod_F l_F!\aut(F)^{l_F}$.
A rooted spanning tree shows $\aut(F)\le v(F)D^{v(F)-1}$.
Using $l_F!\le\nu_F^{l_F}$ therefore gives
$\aut(J)\le C_D^{v(J)}n^{v(J)}Q_0^{e(J)}$.
Since $(n)_b\ge(n/\ee)^b$ and $v(J)\le2e(J)$ this proves the claim.

\begin{proof}[Proof of Proposition~\ref{scale}]
Assume that some target has an edge. It suffices to consider large
$n$ and $N$. Bounded $n$ is covered by increasing the constant to
reach probability one. For $3\le N<N_0$ use $N_0$ in its place and
increase the constant by a factor $\log N_0/\log 3$.

Take $t=\log N$ and let $q$ denote the maximum
$Q_0$ in \eqref{eq:packparam}. We can assume $0<tq<1$. Each target
uses at most $2DN$ nonisolated vertices. By the definition of $q$,
for each connected type $F$ of profile $(b,e)$ that occurs,
\begin{equation}\label{eq:test}
                      1\le\nu_F\le n^b q^e.
\end{equation}

For $s=(b,e)$ put $a=e-b+1$. There are at most $C_D^b b^a$
connected isomorphism types of this profile. To see this, choose a
rooted plane spanning tree in at most $4^b$ ways by its contour walk.
Its traversal orders the vertices. Choose the remaining $a$ edges in
at most $\binom{\binom b2}{a}$ ways. For $a>0$ this is at most
$b^a(\ee b/a)^a\le b^a\exp(O(b))$.

Apply Theorem~\ref{ptc} with $q_{\rm edge}=\pi_{\rm edge}=tq$ and
\[
        \xi=\min\{t,nq\},\qquad k=\lceil\log(1+\xi)\rceil,
              \qquad \ell=t .
\]
The choice of $k$ balances the two tests. To count the types we must
pay for the $a$ extra edges. In the packing test a tree has no extra
edges, but its expected number of labelled placements at probability
$q$ is of order $n(nq)^e$ up to an exponential factor in $b$.

\smallskip\noindent\textit{Types.}
For $b\le t$ and $a\ge1$ we have
\[
 b^{a-1}\le\min\{t^e,n^{a-1}\}\le\min\{t^e,(nq)^e\}=\xi^e .
\]
Indeed $b\le n$ and $n^bq^e\ge1$ by \eqref{eq:test}.
Thus $b^a\le b\exp(ke)$, also for $a=0$. Since $e\le Db/2$,
summing the type count over $e$ gives at most $\exp(O_D(kb))$
types of order $b$. This proves \eqref{typecheck} for sufficiently
large $C$, as orders above $t$ were dealt with in Section~\ref{sec:ptc}.

\smallskip\noindent\textit{Placements.}
For every order we have
\begin{equation}\label{graphpack}
           \nu_s\le\min\{n,C_D^b\min\{b,t\}^a n^b q^e\}.
\end{equation}
When $b\le t$ sum \eqref{eq:test} over all types of the profile,
since a packing may mix types. When $b>t$, use
$\nu_s\le2DN\le2D\ee^b$ and $n^b q^e\ge1$.
The ratio in the packing test is
\[
 \frac{\ee^k t^{b-1}\nu_s}{n^b(tq)^e}
       =\frac{\ee^k\nu_s}{t^a n^b q^e}.
\]
If $a\ge1$, \eqref{graphpack} bounds it by
$C_D^b\ee(1+t)\min\{1,b/t\}\le 2\ee b C_D^b$.
For a tree it is at most
$\ee(1+nq)\min\{C_D^b,(nq)^{-e}\}$, again at most a fixed
constant to the power $b$.
Theorem~\ref{ptc} now gives the conclusion at $Lq\log N$.
Use \eqref{eq:packparam} to return to $\pE(\cH,n)$.
\end{proof}

\subsection{The density exponent and the logarithmic lower bound}
\label{sec:mono-proof}
We turn to Corollary~\ref{mono}. We first prove \eqref{exponent}
using the packing estimate \eqref{eq:packparam}. When $\lambda>m_*$,
a packing of a fixed graph gives the lower bound in
\eqref{monoexact}. The matching upper bound is the subject of
Sections~\ref{sec:sharp} and~\ref{sec:padded-coupling}.
Throughout this argument $\nu_F$ denotes $\nu_F(\mathcal A_n)$.

\begin{proof}[Proof of \eqref{exponent} and attainment of $\lambda$ when $\lambda>m_*$]
For each fixed connected $F\in\mathcal A$ with an edge, adjoining
isolates gives $\nu_F\ge1$ for $n\ge v(F)$. If $F$ is repeatable,
then $\nu_F=\lfloor n/v(F)\rfloor$. In \eqref{eq:packparam} these
give lower bounds of orders $n^{-v(F)/e(F)}$ and
$n^{-(v(F)-1)/e(F)}$, respectively. Since the ordinary density of
a graph is at most the largest density of a component, we may
approach $m_*$ by connected graphs. Taking fixed graphs approaching
$m_*$ and, when positive, $\lambda$ in turn gives
\[
 \liminf_{n\to\infty}\frac{\log\pE(\mathcal A_n,n)}{\log n}
       \ge -1/\kappa.
\]

For any $u>m_*$, a connected $F\in\mathcal A$ with $d_1(F)\ge u$
satisfies $u(v(F)-1)\le m_*v(F)$, so $v(F)\le u/(u-m_*)$.
There are only finitely many such types. If $\lambda>m_*$, taking
$m_*<u<\lambda$ shows that the supremum defining $\lambda$ is attained.

Now take $u>\kappa$. None of these finitely many types is repeatable,
so subgraph closure bounds each of their packing numbers by a constant.
Their terms in \eqref{eq:packparam} are $O_{\mathcal A,u}(n^{-1/m_*})$.
All other terms are at most $n^{-1/u}$ since $\nu_F\le n$.
Apply Theorem~\ref{main} and let $u\downarrow\kappa$ to obtain
\eqref{exponent}.
\end{proof}

\begin{proof}[Proof of the lower bound in \eqref{monoexact}]
Suppose $\lambda>m_*$. Choose a repeatable $F$ with $d_1(F)=\lambda$
and $e(F)=h$, and put $r=v(F)$. The class $\mathcal A_n$ contains
$\lfloor n/r\rfloor F$ padded with isolates. Let $U$ be the minimum
number of vertices left uncovered by a vertex-disjoint packing of
copies of $F$ in $G(n,p)$. Universality requires $U<r$.

Each vertex belongs to at most $K n^{r-1}$ potential copies of $F$
for a constant $K=K(F)$. A vertex in no copy is necessarily uncovered.
At $p=cn^{-1/\lambda}(\log n)^{1/h}$, Harris's inequality for the
decreasing events that these copies are absent gives
\[
 \EE U\ge n(1-p^h)^{K n^{r-1}}\ge n^{1-2Kc^h}
\]
for large $n$, since $h/\lambda=r-1$. Choose $c$ so that $2Kc^h<1/4$.

Expose the edges from $i$ to $[i-1]$ at step $i$. Changing one step
alters $U$ by at most $r$, since discarding the one copy, if any,
through $i$ leaves the rest of a packing intact. Thus the
vertex-exposure martingale has differences bounded by $r$, and
$\operatorname{Var}U\le nr^2$ by orthogonality~\cite[Chapter~3]{BLM}.
Chebyshev's inequality gives $U\ge n^{3/4}$ with high probability,
which rules out universality.
\end{proof}

\subsection{The upper bound with a density gap}\label{sec:sharp}
Fix $A>0$ and suppose $\lambda>m_*$. Put $t=\lambda$ and
$\eta=t-m_*$. By Section~\ref{sec:mono-proof} there is a repeatable
graph of $1$-density $t$ with $h$ edges. Write $r_0$ for its order,
so $t=h/(r_0-1)\ge1$.

The key is to pay for a logarithm once per critical subgraph.
Paying once per edge, as in Theorem~\ref{main}, would lose the desired
exponent when $h>1$. We first describe a model in which whole
subgraphs can be chosen independently. We then find the subgraphs
to replace in each target. Finally, a coupling puts these independent
choices inside $G(n,p)$.

\subsubsection{An embedding lemma for edges and blocks}
Allow ordinary edges, unary coordinates $(x,i)$ with a fixed finite
set of labels $i$, and a fixed list $\mathcal R$ of types called
blocks, with $r_R\ge2$ roles each. Block supports in each target
are pairwise disjoint. Keep the fixed bound $d$ on the number of
coordinates at a vertex. For a profile $s$ of order $b$ write
\[
 f=f(s)=\#\{\text{ordinary and unary coordinates}\},\quad
 w(s)=\sum_R(r_R-1)c_R,\quad
 \rho(s)=b-w(s)-f/t.
\]
A connected selection with $f=0$ is necessarily one block. If $f>0$,
contract its disjoint blocks. There are then at most $f+1$ vertices,
each representing at most $r_*=\max(\{2\}\cup\{r_R\})$ roles. Hence
\begin{equation}\label{contraction}
                       b\le2r_* f.
\end{equation}

\begin{lemma}\label{mixed}
Fix $t,\gamma,c,A>0$ and $K_0\ge1$. Suppose that for every
occurring connected profile with $f>0$,
\begin{equation}\label{mixedtest}
                \nu_s\le K_0^b n^{\rho(s)-\gamma b}.
\end{equation}
Independently include ordinary and unary coordinates with probability
$c n^{-1/t}$ and each physical $R$-block with probability
$T(\log n)n^{1-r_R}$. For sufficiently large fixed $T$ and all
large $n$, this host simultaneously embeds all the targets with
probability at least $1-n^{-A}$.
\end{lemma}

\begin{proof}
Write $a=\log n$. Apply Theorem~\ref{ptc} with $N=n$, $k=1$ and
$\ell=a$. For a sufficiently large fixed $J$, take
\[
\begin{array}{c|cc}
\text{coordinate}&q&\pi\\ \hline
\text{ordinary edge or unary label}&n^{-1/t}a^{-J-1}&n^{-1/t}a^{-1}\\
\text{block of type }R&n^{1-r_R}a&n^{1-r_R}a
\end{array}
\]
We need only count small types. By listing their coordinates
there are at most $(C_1 a)^{C_1 b}$ types of order $b\le a$.
When $f>0$, \eqref{contraction} gives
$q(F)/\pi(F)=a^{-J f}\le a^{-Jb/(2r_*)}$.
Take $J>2r_* C_1$. This proves \eqref{typecheck}, since the
types with $f=0$ form a fixed list.

For $f>0$ the polynomial saving in \eqref{mixedtest} absorbs
all the powers of $\log n$. Explicitly, by $f\le db$ and
$1+g(s)\le b$,
\[
 \frac{\ee a^{1+g(s)}\nu_s}{n^b q(s)}
   \le\ee\left(K_0 a^{1+(J+1)d}n^{-\gamma}\right)^b .
\]
For a single block $g(s)=0$, $\nu_s\le n$ and $n^bq(s)=na$,
so \eqref{packcheck} holds here too.
Finally $L n^{-1/t}/a\le c n^{-1/t}$ for large $n$.
Take $T\ge L$ for the blocks.
\end{proof}

\smallskip\noindent\textit{Prescribed images.}
Unary coordinates allow us to fix a bounded number of vertex images.
Suppose these images are distinct. On the remaining $n$ positions, the requirement that
$x$ be adjacent to the $i$th prescribed image is the coordinate $(x,i)$.
The edges within the fixed set must have been realised, and the edges
on and from the free positions must be fresh. Assume there are at most
$K$ unary coordinates per target. The following density
inequalities, with any fixed $\beta>0$, imply \eqref{mixedtest} whenever $f>0$.
\[
 \rho(s)-1\ge\beta f\quad\text{without unary coordinates},\qquad
 \rho(s)\ge\beta f\quad\text{with a unary coordinate}.
\]
Indeed $\nu_s\le n$ in the former case and $\nu_s\le K$ in the latter.
Use \eqref{contraction} with $\gamma=\beta/(2r_*)$ and $K_0=\max(1,K)$. This argument
requires a common prescribed image for each label across the family.
Polynomially many fixed choices of prescribed images can be handled by
increasing $A$ and taking a union bound.

\subsubsection{The exceptional set and the critical blocks}
Call a graph $F$ with an edge \emph{weakly $1$-balanced} if
$d_1(J)\le d_1(F)$ for every subgraph $J$ on at least two vertices.
It is \emph{strictly $1$-balanced} if the inequality is strict for
every such proper subgraph.

Call a connected graph $F\in\mathcal A$ with an edge \emph{exceptional}
if $d_1(F)>t$, or if $d_1(F)=t$ and $e(F)<h$. There are only finitely
many exceptional types, since
\[
 t(v(F)-1)\le e(F)\le m_*v(F)=(t-\eta)v(F)
 \quad\Longrightarrow\quad v(F)\le t/\eta.
\]
By the definitions of $\lambda$ and $h$, no exceptional $F$ is
repeatable. Choose $j_F$ with $j_F F\notin\mathcal A$.
Subgraph closure implies that every $H\in\mathcal A_n$ contains
fewer than $j_F$ vertex-disjoint copies of $F$.

For each $H\in\mathcal A_n$, choose a maximal packing of each
exceptional type in $H$ and let $X$ be the union of their vertex sets.
Then
\begin{equation}\label{badsize}
                   |X|\le\sum_{F\ {\rm exceptional}}(j_F-1)v(F)
                         =O_{\mathcal A}(1).
\end{equation}
By maximality every exceptional copy meets $X$. We use $X$ only
to choose the blocks and keep all its vertices and incident edges
in the embedding problem.

The next argument is related to the contraction of subgraphs of
maximum $1$-density by Gerke and McDowell~\cite[Section~3]{GM}.
We keep track of the individual vertices in each part, since
external edges may need specific endpoints.
In $H-X$ call a nonempty set $U$ tight if $e_H(U)=t(|U|-1)$, where
$e_H(U)$ counts the edges induced by $U$. Every nonempty $U\subseteq V(H)\setminus X$ satisfies $e_H(U)\le t(|U|-1)$ by summing over connected
components. Equality implies connectivity. If tight sets $U,W$ meet,
\[
 e_H(U)+e_H(W)\le e_H(U\cup W)+e_H(U\cap W)
 \le t(|U\cup W|-1)+t(|U\cap W|-1)=e_H(U)+e_H(W).
\]
Thus their union is tight. Since singletons are tight, the maximal
tight sets partition $V(H)\setminus X$. They have order at most
$t/\eta$. Each nonsingleton part induces a graph $R$ with
$e(R)=t(v(R)-1)$, and each edge-bearing subgraph $J$ of $R$
satisfies $e(J)\le t(v(J)-1)$. Equality implies connectivity and
$e(J)\ge h$, by the definition of $X$.

Replace the edges internal to each nonsingleton part by one block
of type $R$, using its graph automorphism group on the roles.
Keep all other edges ordinary. The list of possible types is finite,
and all incidence bounds depend only on the fixed data.

For instance, for $t=3/2$ a bow tie in $H-X$ is tight. Its two
triangles cannot be used as separate disjoint blocks. The union rule
places both inside one block, possibly a larger one. This is why the
coupling must allow weak balance.

\begin{lemma}\label{mixedcheck}
The family obtained from $\mathcal A_n$ by this replacement satisfies
\eqref{mixedtest} for some $\gamma>0$ and $K_0\ge1$ depending only
on $\mathcal A$.
\end{lemma}
\begin{proof}
Fix a connected selection of profile $s$ with $f>0$. Restoring the
internal edges of its selected blocks gives a connected subgraph
$J\subseteq H$ on the same $b$ vertices. Since the block edges and
ordinary edges are disjoint, $e(J)=tw(s)+f$. Hence
\[
         \rho(s)=b-e(J)/t\ge(\eta/t)b.
\]

Suppose $\rho(s)\le1$. If the selection avoids $X$, its support
$U$ satisfies
\[
       t(b-1)\le e(J)\le e_H(U)\le t(b-1).
\]
Thus $U$ is tight and lies in a single maximal tight part. All edges
within that part were replaced by its block, contradicting $f>0$.
Every such selection therefore meets $X$, so \eqref{badsize} gives
$\nu_s=O_{\mathcal A}(1)$.

If $\rho(s)>1$, then $h\rho(s)=hb-(r_0-1)e(J)$ is an integer.
Consequently $\rho(s)\ge1+1/h$ and
\[
    \rho(s)-1\ge\frac{\rho(s)}{h+1}
                 \ge\frac{\eta b}{t(h+1)}.
\]
Since $\nu_s\le n$ in this case, both cases give \eqref{mixedtest}
with $\gamma=\eta/(t(h+1))$ and a sufficiently large $K_0$.
\end{proof}

\subsubsection{Putting the blocks back}
The next lemma supplies the independent coordinates used in
Lemma~\ref{mixed}. We prove it in Section~\ref{sec:padded-coupling}.
\begin{lemma}[Coupling for a weakly $1$-balanced graph]
\label{lem:padded-independent-blocks}
Let $F$ have $r\ge2$ vertices, no isolates, and $s=\rho(r-1)>0$
edges, where $\rho\ge1$. Assume that
$e(J)\le\rho(v(J)-1)$ whenever $J\subseteq F$ has at least two
vertices, and that every edge-bearing $J$ attaining equality has at
least $h>0$ edges. Fix $T>0$. For all sufficiently large constants
$C=C(F,h,T)$ there is a coupling of $G(n,p)$ and a random collection
$\mathcal K$ that retains each copy of $F$ independently with
probability $\pi$, where
\[
 p=Cn^{-1/\rho}(\log n)^{1/h},
 \qquad \pi=Tn^{1-r}\log n.
\]
With probability at least $1-O(n^{-1/2})$ all members of $\mathcal K$ occur in $G(n,p)$.
\end{lemma}

\begin{proof}[Proof of the upper bound in \eqref{monoexact}]
Expose an ordinary layer at $n^{-1/t}$ and an
independent graph layer at $C_R n^{-1/t}(\log n)^{1/h}$ for each possible
block type $R$. Use the coupling lemma independently in these layers,
choosing $T$ first for Lemma~\ref{mixed} with $c=1$ and error exponent
one. By Lemma~\ref{mixedcheck}, with probability $1-O(n^{-1/2})$ the
ordinary layer and the independent block systems embed the whole
transformed family and every selected block is present in its layer.
On this event expanding the blocks embeds every original target.
The constants are uniform since the list is fixed.

Take an integer $j>2A$ and repeat the entire trial independently $j$
times. The probability that every trial fails is $O(n^{-j/2})\le n^{-A}$
for large $n$. The union of all graph layers has independent edge
indicators of probability at most the sum of their probabilities,
which is at most the asserted large constant multiple.
\end{proof}

\subsection{Independent copies inside the random graph}
\label{sec:padded-coupling}

We prove Lemma~\ref{lem:padded-independent-blocks}. For a strictly
$1$-balanced graph a stronger, nearly lossless coupling is known
\cite[Theorem~1.6]{BHKMP}. We need weak balance, for which we use
Riordan's sequential tests with private coins
\cite[Section~5, proof of Theorem~8]{Riordan}.
The issue is how much a previous negative answer can lower the next
success probability. A degree bound suffices for most overlaps. At
equality in the density bound we must count more carefully, or we
lose powers of $\log n$.

Write $L=\log n$, use $r,s,\rho,h,T,C,p,\pi$ as in the lemma, and
identify a copy of $F$ with its edge set. The balance condition implies
that $F$ is connected, since $c$ components would give
$s\le\rho(r-c)$. Different copies on the same vertex set have
different edge sets and receive separate indicators.

\subsubsection{A local picture of the independent copies}

Regard each selected copy as a node joined to its $r$ vertices.
In this bipartite incidence graph, a walk of length two between
vertices can represent a graph edge of a selected copy. The useful
feature is that with high probability no two short cycles have
intersecting supports. This is a local form of the cycle argument in
Riordan~\cite[Lemma~19 and Corollary~22]{Riordan}.

\begin{lemma}\label{lem:zc-rooted}
Write $P$ for the graph given by the union of the selected copies
in $\mathcal K$. With probability $1-O(n^{-1/2})$ we have
$\Delta(P)=O(L)$ and the following holds simultaneously.
For every spanning subgraph $S$ of $F$ with $m\ge1$ edges, the
number of embeddings of $S$ in $P$ with both ends of a designated
edge sent to prescribed vertices is at most
\begin{equation}\label{eq:rootedcount}
           O_{F,T}\big(n^{r-1-m/\rho}L^{m/h-1}\big).
\end{equation}
This includes the placements of all isolated vertices of $S$.
\end{lemma}
\begin{proof}
The number of selected copies at any vertex has binomial distribution
with mean at most $aL$, where $a$ depends on $F,T$. The probability of
at least $j$ is at most $(\ee aL/j)^j$, by counting $j$-subsets.
Take $j=\lceil bL\rceil$ for sufficiently large $b$ and sum over vertices.
Except with probability $O(n^{-2})$, each vertex belongs to $O(L)$
copies, giving the degree bound.

Call a cycle in the incidence graph \emph{short} if it uses at most
$s+1$ copy nodes. Its support consists of all vertices of these copies,
including those off the cycle. With probability $1-O(n^{-1/2})$,
no two distinct short cycles have intersecting supports. In fact,
for any connected collection of $z\le 2s+2$ selected copies on $u$
vertices, the incidence graph has cycle rank
\[
                rz-(u+z)+1=(r-1)z-u+1.
\]
Two different cycles in this graph give rank at least two, so
$u-(r-1)z\le-1$. Each of the boundedly many such patterns has
expected count $O(n^u\pi^z)=O(n^{-1}L^z)$. Two short cycles
whose supports intersect would give such a pattern by taking all
their copies. This count allows distinct copies on the same support.
Work henceforth with no such pattern present.

First take one connected component $B$ of $S$. With the image of
one vertex prescribed, we claim an upper bound of
\[
      O_{F,T}\big(n^{v(B)-1-e(B)/\rho} L^{e(B)/h}\big),
\]
with an extra factor $1/L$ if an edge is prescribed instead.
An isolated vertex gives one. If the exponent of $n$ is positive,
even the $O(L^{v(B)-1})$ choices along a spanning tree suffice.
Thus only the tight case $e(B)=\rho(v(B)-1)>0$ needs a proof.

Split at each cut vertex into two connected subgraphs with edges,
meeting only at that vertex. Both $e$ and $v-1$ add, so both parts
must be tight by balance. Continue until each piece has no cut
vertex, allowing a single edge as a piece. Each has at least $h$
edges, so there are at most $e(B)/h$ pieces.

\smallskip\noindent\textit{Where can one piece lie?}
We claim that its vertices lie in one selected copy or in the
support of one short cycle. Choose an inclusion-minimal collection
of selected copies covering its image edges. There are at most $s$
copies, as each has a private edge of the piece. If there is only
one copy we are done. Otherwise each copy meets the others in at
least two vertices.
Indeed, no contact would disconnect the piece, and a single
contact would separate the private edges on the two sides.

The cover is connected because the piece is connected and each
copy supplies an edge. Delete the vertex nodes of degree one from
its incidence graph. The remaining graph is connected with minimum
degree at least two. It has cycle rank at most one by the pattern
bound above. Hence it is a cycle. Every copy node survives,
proving the claim. See Figure~\ref{fig:bags}.

\begin{figure}[ht]
\centering
\begin{tikzpicture}[x=1cm,y=1cm,thick,
  pt/.style={circle,fill,inner sep=1.95pt},
  bag/.style={draw,rectangle,rounded corners=1pt,fill=black!6,minimum width=6mm,
              minimum height=5.5mm,font=\small,inner sep=2pt}]
  \node[bag] (a) at (-1.25,0) {$A$};
  \node[bag] (b) at (.6,1) {$B$};
  \node[bag] (c) at (.6,-1) {$C$};
  \node[bag] (d) at (2.65,0) {$D$};
  \node[pt,label=above:$x$] (x) at (-.7,1) {};
  \node[pt,label=above:$y$] (y) at (1.45,0) {};
  \node[pt,label=below:$z$] (z) at (-.7,-1) {};
  \node[pt] (u) at (-2.15,0) {};
  \node[pt] (v) at (1.5,1.34) {};
  \node[pt] (w) at (1.5,-1.34) {};
  \node[pt] (l) at (3.55,.66) {};
  \node[pt] (r) at (3.55,-.66) {};
  \draw (a)--(x)--(b)--(y)--(c)--(z)--(a)
     (a)--(u) (b)--(v) (c)--(w) (y)--(d)--(l) (d)--(r);
  \draw[->] (3.98,0)--(4.78,0);
  \begin{scope}[xshift=7.25cm]
  \node[pt,label=above:$x$] (xx) at (-.7,1) {};
  \node[pt,label={[label distance=7pt]left:$y$}] (yy) at (1.45,0) {};
  \node[pt,label=below:$z$] (zz) at (-.7,-1) {};
  \node[pt] (uu) at (-2.15,0) {};
  \node[pt] (vv) at (1.5,1.34) {};
  \node[pt] (ww) at (1.5,-1.34) {};
  \node[pt] (ll) at (3.55,.66) {};
  \node[pt] (rr) at (3.55,-.66) {};
  \draw (xx)--(uu)--(zz)--(ww)--(yy)--(vv)--(xx)
        (yy)--(ll)--(rr)--(yy);
  \draw[line width=1.65pt] (xx)--(yy)--(zz)--cycle;
  \node[font=\small] at (-1.22,0) {$A$};
  \node[font=\small] at (.72,.84) {$B$};
  \node[font=\small] at (.72,-.84) {$C$};
  \node[font=\small] at (2.8,0) {$D$};
  \end{scope}
\end{tikzpicture}
\caption{The incidence graph of four selected triangles and their
union. The triangle $xyz$ in bold uses one edge from each of
$A,B,C$. These three copies form a cycle in the incidence graph.
A piece without a cut vertex cannot extend from $xyz$ into $D$.}
\label{fig:bags}
\end{figure}
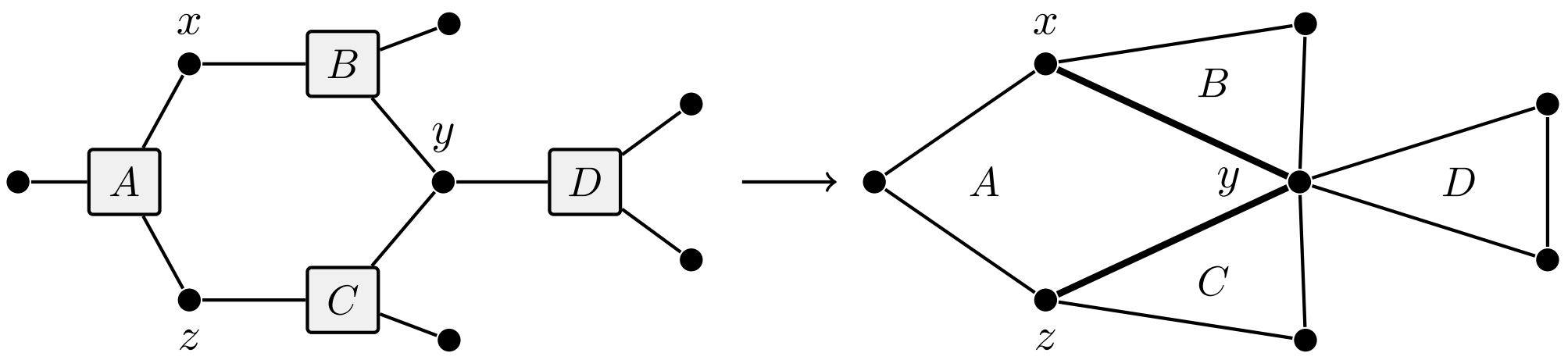

A given vertex belongs to $O(L)$ selected copies and at most one
short cycle support. A given pair belongs to at most two selected
copies, since two give a short $4$-cycle and three would give two
such cycles. Each copy and each short cycle support has bounded
size. Thus we can place a piece in $O(L)$ ways from a prescribed
vertex, or $O(1)$ ways from a prescribed edge. Start with a piece
containing the prescribed vertex or edge and place the others in
an order in which each shares a vertex with the part already
placed. The bound on the number of pieces proves the claim.

For each component away from the designated edge, first choose
an image of one vertex in at most $n$ ways. Multiplying the
component bounds gives \eqref{eq:rootedcount}. Exactly one component
saves the factor $L$ and needs no initial vertex choice.
\end{proof}

\subsubsection{Exposing copies one at a time}
\begin{lemma}[Conditioning on failed tests]\label{lem:zc-failed}
In a product of independent Bernoulli coordinates, let $A$ and
$(A_i)_{i\in J}$ be events each requiring a specified set of coordinates
to equal one. Let $U$ consist of those $i\in J$ whose set meets that of
$A$. Whenever the conditioning event has positive probability and
$\Pr(A)>0$,
\[
 \Pr\Bigl(A\,\Bigm|\,\bigcap_{i\in J}\overline A_i\Bigr)
 \ \ge\ \Pr(A)\left(1-\sum_{i\in U}\Pr(A_i\mid A)\right).
\]
The same statement applies after any specified set of coordinates has
been fixed to one, with the supports taken among the remaining
coordinates.
\end{lemma}

\begin{proof}
Two increasing functions of independent Bernoulli coordinates have
nonnegative covariance. Indeed, condition on the last coordinate.
The conditional covariance is nonnegative by induction and the two
conditional means increase with the last coordinate, so their
covariance is also nonnegative. Negating one function gives the
opposite sign for an increasing and a decreasing function.

Put $D=\bigcap_{i\in J\setminus U}\overline A_i$. The events $A$ and $D$
are independent. Conditional on $A$, the remaining coordinates have a
product law. Since $D$ is decreasing, the preceding inequality gives
$\Pr(A_i\mid A,D)\le\Pr(A_i\mid A)$. In the conditional probability in
the statement first condition on $D$. Its numerator in this space is at
least $\Pr(A\mid D)(1-\sum_{i\in U}\Pr(A_i\mid A,D))$, and its denominator
is at most one. This yields the assertion when its right-hand side is
positive. The other case follows from nonnegativity.
\end{proof}

\begin{proof}[Proof of Lemma~\ref{lem:padded-independent-blocks}]
Order the physical copies as $E_1,\ldots,E_M$. Start with $G(n,p)$
and independent uniform $[0,1]$ variables $U_1,\ldots,U_M$, independent
also of $G$. We will choose indicators $K_j$ for membership in
$\mathcal K$. At each step use only the previous selections to
compute
\[
 a_j=\Prb(E_j\subseteq G\mid K_1,\ldots,K_{j-1}).
\]
When $a_j$ is large enough we thin the available copies to obtain
selection probability $\pi$. Otherwise we use the coin alone.
More precisely set
\[
 K_j=
 \begin{cases}
 \mathbf1_{\{E_j\subseteq G\}}\mathbf1_{\{U_j\le\pi/a_j\}}
       & a_j\ge p^s/2,\\
 \mathbf1_{\{U_j\le\pi\}} & a_j<p^s/2 .
 \end{cases}
\]
Here $2\pi/p^s=2TC^{-s}L^{1-s/h}\le1$ for large $C$.
Each conditional probability of selection equals $\pi$, so the
$K_j$ are independent.

Fix any history up to step $j-1$ of positive probability.
Along it all earlier thresholds are constants. Selections by the first rule force the edges in
their union $R$ to be present. The corresponding coin restrictions
and all previous uses of the second rule affect private coins only.
Each earlier rejection under the first rule excludes the event
\[
               E_i\subseteq G,\quad U_i\le\pi/a_i .
\]
After fixing $R$, apply Lemma~\ref{lem:zc-failed} with the private
coin indicators included among the Bernoulli coordinates.
Let $I$ index the earlier first-rule rejections sharing an edge
of $E_j\setminus R$. Only these matter. For $i\in I$ put
$m_i=|E_i\cap(R\cup E_j)|\ge1$.
The corresponding summand is $(\pi/a_i)p^{s-m_i}\le2\pi p^{-m_i}$,
so
\begin{equation}\label{eq:loss}
        a_j\ge p^{|E_j\setminus R|}
                         \left(1-\sum_{i\in I}2\pi p^{-m_i}\right).
\end{equation}

Inequality~\eqref{eq:loss} holds at every such history. Now take
any outcome of the process for which the graph $P$ of selected
copies satisfies Lemma~\ref{lem:zc-rooted}. For \emph{every} selected
$E_j$ we have $R\cup E_j\subseteq P$. This is a statement about
the outcome. The conditional probabilities in \eqref{eq:loss}
still refer only to the history before step $j$.

For each $i\in I$ pull back $E_i\cap(R\cup E_j)$ to a spanning
subgraph $S$ of $F$ and designate an edge mapped into $E_j\setminus R$.
The choices of $S$, designated edge and its oriented image are
bounded in terms of $F$. Each embedding of $S$ specifies the
entire copy $E_i$ because $S$ retains all $r$ vertices. Thus on the
event of Lemma~\ref{lem:zc-rooted}, the loss in \eqref{eq:loss}
is at most
\[
  \sum_{m=1}^s O_{F,T}(n^{r-1-m/\rho}L^{m/h-1})\,2\pi p^{-m}
       =\sum_{m=1}^s O_{F,T}(C^{-m})<\tfrac12
\]
for sufficiently large $C$. Hence $a_j\ge p^s/2$ at every selected
step. All selected copies come from the first rule and are present in
$G$. Lemma~\ref{lem:zc-rooted} gives the stated probability.
\end{proof}

This proves Lemma~\ref{lem:padded-independent-blocks} and completes
the proof of Corollary~\ref{mono}.

\section{Proof of the polynomial transfer criterion}\label{sec:ptc-proof}
We work in the coordinate model of Section~\ref{sec:ptc}. We may
assume that some target requires a coordinate. A source is a
nonempty connected selection, and $\cF$ contains one representative
of each source type occurring in the family.

\subsection{The host polynomial and the embedding identity}\label{sec:source}
We now introduce the weights promised in Section~\ref{sec:method}.
They depend only on the packing bounds for the family. We first
construct $Q$ and recover the embedding counts from it. We then
state the deterministic and probabilistic lemmas that together
prove Theorem~\ref{ptc}.

\subsubsection{Keeping track of rare subgraphs}
When two connected graphs overlap, their common edges can have
several components. For instance, two paths might share only their
first and last edges. In a moment calculation we will place a new
copy against the union of many earlier copies. A triangle in the
overlap could get its three edges from three different earlier copies.
What we know for certain is that this triangle occurs in the
\emph{new} copy. We put a limit on how often this can happen.

For every occurring profile $i$ of order $b$, prepare a list of
\[
                         m_i=K^b\nu_i
\]
positions, called bin $i$. Here $K$ is a sufficiently large fixed
integer. How many positions should one copy of $F$ use?
The different components of an overlap are disjoint. Thus it
suffices to use exactly
\[
                       h_{iF}=\nu_i(F)
\]
positions, the maximum number of disjoint sources of profile $i$
in $F$. For instance, a triangle uses just one position in each
of the edge, two-edge path and triangle bins. A path on four
vertices uses two edge positions. The positions for a given copy
are ordered, and all choices within a bin must be distinct across
the packing.

Two simple facts about this choice will be used throughout.
\begin{enumerate}
\item Packing numbers add over connected components. If $P$ is
the packing of components of a selection $J$, then
\begin{equation}\label{eq:add}
             x_i(P):=\sum_{F\in P}\nu_i(F)=\nu_i(J)\le\nu_i .
\end{equation}
Here and below a sum over members uses their types, with repetitions.
Indeed each connected source lies in just one component.
\item In each target $H$ let $D_i$ be the union of a maximal disjoint
collection of profile $i$. For an occurrence of $F$ in $H$ we have
\begin{equation}\label{eq:hit}
      |D_i|\le b\nu_i,\qquad \nu_i(F)\le |V(F)\cap D_i|.
\end{equation}
Every profile-$i$ source meets $D_i$ by maximality, and disjoint
sources must meet it at distinct vertices.
\end{enumerate}

Choose $K$ so that, putting $\lambda_i=b/K^b$ for a profile of
order $b$, we have
\begin{equation}\label{eq:thin}
 \lambda_i\le\tfrac14,\qquad
 \sum_i\lambda_i\le1,\qquad |D_i|\le\lambda_i m_i.
\end{equation}
This is possible since there are at most $(db+1)^{|\mathcal T|}$
profiles of order $b$. The last inequality is just \eqref{eq:hit}.

\subsubsection{The host polynomial}
For any coordinate $f$ of type $a$ write $p_f=p_a$.
In the host put
\[
 Y_f=\frac{\mathbf1_{\{f\ {\rm present}\}}}{p_f}-1,\qquad
 Y_I=\prod_{f\in I}Y_f,\qquad \wt(I)=\prod_{f\in I}p_f.
\]
A host copy is a pair $(F,\phi)$, where $F\in\cF$ and
$\phi:V(F)\hookrightarrow[n]$ is an injection. We count injections
separately even when their images as coordinate sets coincide.
All copies on the potential host are allowed, irrespective of
which coordinates are present. A host packing uses disjoint vertex
images. For such a packing $P$ use the same sum $x_i(P)$ as
in \eqref{eq:add}. In the host it may exceed $\nu_i$. Define
\begin{equation}\label{eq:Q}
 Q(z)=\sum_{P\ {\rm host\ packing}}
   \prod_{(F,\phi)\in P}\frac{z_F Y_{\phi F}}{n^{v(F)}}
   \prod_i\frac{(m_i)_{x_i(P)}}{m_i^{x_i(P)}} .
\end{equation}
A falling factorial with too many factors is zero. The last product
is the probability of no collision if every copy of $F$ makes
$h_{iF}$ independent uniform draws from each bin $i$. Equivalently,
we sum over injective assignments and give each used position in bin
$i$ weight $1/m_i$. We will use both descriptions.

Put
\begin{equation}\label{eq:ball}
 m(F)=\min\big(\{n\}\cup\{m_i:h_{iF}>0\}\big),\qquad
 \DD(R)=\left\{z:\sum_{F\in\cF}\frac{|z_F|}{m(F)R^{v(F)}}\le1\right\}.
\end{equation}
Every copy of $F$ uses a vertex and at least one position in each
indicated bin. Moreover each copy uses a position in one of the
finitely many bins for profiles consisting of a single coordinate.
Each such bin has size at most $K^{r_*}CN$. Consequently
\begin{equation}\label{eq:degree}
       \deg_{z_F}Q\le m(F),\qquad
       \sum_{i:\, j(i)=1}m_i=O(N).
\end{equation}
In particular every nonempty packing uses one of these $O(N)$
positions, even when $n$ is much larger than $N$.

\subsubsection{Recovering the number of embeddings}
For a target packing $P$ write $w(P)$ for the number of vertices it
uses and $\partial_P$ for one differentiation with respect to $z_F$
per member of type $F$, including repetitions. Put
$A_m(x)=m^x/(m)_x$ for $0\le x\le m$.
We pad all targets to order $n$ and write $\emb(H,G)$ for the number
of bijections meeting their requirements.

\begin{lemma}[Embedding identity]\label{identity}
For each realisation $G$ of the host,
\begin{equation}\label{eq:identity}
 \frac{\emb(H,G)}{n!\wt(H)}
  =\sum_{P\ {\rm packing\ in}\ H}\partial_P Q(0)\,
                 A_n(w(P))\prod_i A_{m_i}(x_i(P)).
\end{equation}
\end{lemma}
\begin{proof}
Average $\prod_{f\in H}(1+Y_{\pi f})$ over uniform bijections $\pi$.
The result is the left side. On expansion, each selected set of
coordinates has a unique packing $P$ of connected components.

Fix an identification of each component with its representative.
In $\partial_P Q(0)$ each differentiation assigns a host copy
to the corresponding component. For $j$ equal types the $j!$
matchings are exactly the factor from differentiating $z_F^j$.
The disjoint injections together give one injection of the $w(P)$
selected vertices, and each such injection occurs once. The
auxiliary factors in \eqref{eq:identity} cancel the position
probabilities in \eqref{eq:Q}. They are defined since
$x_i(P)\le\nu_i\le m_i$ by \eqref{eq:add}. Finally
$n^{-w(P)} A_n(w(P))=1/(n)_{w(P)}$, the probability that a uniform
bijection extends the specified injection.
\end{proof}

For example, if $P$ consists of two single edges, the derivative
gives two orders for each unordered pair of disjoint host copies.
The factors $A_n(4)$ and $A_{m_i}(2)$ correct the vertex and
single-edge position probabilities, respectively. The only difference
between the two corrections is that all $n$ vertices might be used,
whereas at most a quarter of an auxiliary bin can be used in a target.

\subsubsection{Proof of the criterion}
We combine the embedding identity with two lemmas. The first
applies to a fixed host. The second supplies a single event on
which the first applies to every target.

\begin{lemma}[Deterministic transfer]\label{transfer}
There is a fixed $R>1$ such that, whenever $Q$ has no zeros on
$\DD(R)$, the right side of \eqref{eq:identity} is at least
$\exp(-n/100)$ for every target.
\end{lemma}

\begin{lemma}[Nonvanishing of the host polynomial]\label{lem:nonvanishing}
Fix $R>1$ and $A>0$. Under the hypotheses of Theorem~\ref{ptc},
there are constants $L,n_0,N_0$ depending only on $R$, $A$ and
the fixed data such that, for $n\ge n_0$ and $N\ge N_0$, if
$p_a\ge\min\{1,L\pi_a\}$ for every $a$, then
\[
 \Prb\big(Q(z)\ne0\text{ for all }z\in\DD(R)\big)\ge1-N^{-A}.
\]
\end{lemma}

\begin{proof}[Proof of Theorem~\ref{ptc}]
Choose $R$ as in Lemma~\ref{transfer} and apply
Lemma~\ref{lem:nonvanishing} with this $R$ and the prescribed $A$.
On the resulting event, Lemmas~\ref{identity} and~\ref{transfer} give
\[
 \emb(H,G)\ge n!\wt(H)\exp(-n/100)>0
 \qquad\text{for every target }H.
\]
Thus the host is universal with probability at least $1-N^{-A}$.
\end{proof}

We prove Lemma~\ref{transfer} in Section~\ref{sec:target}.
Section~\ref{momsec} proves Lemma~\ref{lem:nonvanishing} subject to
an estimate for overlapping copies, which we establish in
Section~\ref{sec:overlap}.

\subsection{Positivity by vertex deletion}\label{sec:target}

The issue is cancellation. Even for a single type, knowing
that the individual terms are small gives little control over
a sum of exponentially many signed terms. We first group the
terms so that the total absolute weight of groups through any
given vertex is small. We then expose the group at one vertex.
The only dependence left between disjoint groups comes from the
factors $A_m$.

\subsubsection{A coefficient estimate}
Here and in Section~\ref{momsec} it is convenient to index
derivatives by an ordered list, or word, $\mathbf f=(F_1,\ldots,F_j)$.
Set $\partial_{\mathbf f}=\partial_{F_1}\cdots\partial_{F_j}$.
Repetitions are allowed. Suppose $f$ is a polynomial or a quotient
of polynomials whose denominator has no zeros on the closed ball
$\sum_F |z_F|/r_F\le1$, and $|f|\le B'$ there. Then
\begin{equation}\label{aux:cauchy}
 \frac{|\partial_{\mathbf f}f(0)|}{j!}
           \le \frac{\ee^j B'}{\prod_{a=1}^j r_{F_a}} .
\end{equation}
This is a coefficient bound on a ball. We give an elementary proof.
For $j>0$ take independent random signs $\epsilon_a$ and set
$z=j^{-1}\sum_{a=1}^j\epsilon_a r_{F_a} e_{F_a}$,
where $e_F$ is a coordinate vector. The coefficient of $t^j$ in
$f(tz)$ has modulus at most $B'$. Indeed, put $t$ uniformly on the
unit circle and average $t^{-j}f(tz)$. All other powers average to
zero. For a quotient, factoring the denominator gives convergent
geometric series on this circle since all its roots have modulus
greater than one.

Multiply this coefficient by $\prod_a\epsilon_a$ and average over
the signs. Each of the $j$ signs must occur an odd number of times
in a surviving term, hence exactly once. The result is
$j^{-j}(\prod_a r_{F_a})\partial_{\mathbf f}f(0)$, even for repeated
letters. Now use $j^j\le\ee^j j!$. For a polynomial with several
separate lists of variables, use independent signs for each list
and extract the total degree with the same $t$. Set variables in
empty lists to zero. The derivative factors multiply and we use
the common supremum only once.

\subsubsection{Marking one component}
A \emph{group} $\gamma$ is a nonempty packing in the target $H$.
Its support is its vertex set, of size $b(\gamma)$. To assign it a
weight, mark one member $I$ of type $F$ and put
\[
     B_F=\frac{\partial_F Q}{Q},\qquad
     z_\gamma=\partial_{\gamma\setminus\{I\}} B_F(0).
\]
Here $Q(0)=1$, so division is defined near zero. The weight is real
and independent of the mark, since $\partial_G B_F=\partial_F B_G$
by the quotient rule. The $B_F$ are the logarithmic derivatives of $Q$.

The reason for dividing by $Q$ is the product rule. For a packing
$P$ containing $I$, differentiate $\partial_F Q=B_F Q$ once for
each remaining member of $P$. The derivatives falling on $B_F$
select the group containing $I$. Thus
\[
 \partial_P Q(0)=\sum_{I\in\gamma\subseteq P}
                  z_\gamma\,\partial_{P\setminus\gamma}Q(0)
       =\sum_{\text{partitions }\Gamma\text{ of }P}
                  \prod_{\gamma\in\Gamma}z_\gamma .
\]
The last equality follows by iteration. For two equal types this
reads $Q''(0)=B_F'(0)+Q'(0)^2$ in their common variable, the same
identity as \eqref{poly:match}.

We claim that for any fixed $B_0>1$ and $\eta=1/100$ we can choose
$R$ so large that zero-freeness on $\DD(R)$ implies
\begin{equation}\label{aux:row}
      \max_{x\in V(H)}\sum_{\gamma\ni x}|z_\gamma| B_0^{b(\gamma)}
                  \le\eta/2 .
\end{equation}
Two estimates explain why this holds for every $H$. First, at most
$C_0^b$ sources of order $b$ in $H$ contain a given vertex, for a fixed
$C_0$. Indeed the primal graph has degree at most $d(r_*-1)$. A
walk of length $2b-2$ around a spanning tree from the vertex determines
the vertex set, which supports at most $db$ coordinates.
If $N_F$ counts the occurrences of $F$ in $H$, we claim that
\begin{equation}\label{aux:count}
                  \sum_{F:v(F)=b} N_F/m(F)\le C_1^b .
\end{equation}
When $m(F)=n$ charge each occurrence to a vertex it contains.
Otherwise choose a bin $i$ attaining the minimum. The occurrence
meets $D_i$ by \eqref{eq:hit}, so charge it to a vertex there.
Summing with the denominators gives at most
$C_0^b(1+\sum_i |D_i|/m_i)\le2C_0^b$ by \eqref{eq:thin}.

Second, at a point of $\frac12\DD(R)$ vary just $z_F$.
The resulting polynomial has at most $m(F)$ roots by
\eqref{eq:degree}, each at distance at least $m(F)R^{v(F)}/2$.
The logarithmic derivative is a sum of reciprocal differences
from these roots. Thus
\[
       \left|\frac{\partial_F Q}{Q}\right|\le 2R^{-v(F)}
                        \quad\text{on }\tfrac12\DD(R).
\]
For a group $\gamma$ through $x$, mark its unique member containing
$x$, of type $F$. Order its other $j$ members and let their types
be $G_1,\ldots,G_j$. Applying \eqref{aux:cauchy} to $B_F$ on
$\tfrac12\DD(R)$ gives
\[
 \frac{|z_\gamma|}{j!}\le 2R^{-v(F)}
       \prod_{a=1}^j\frac{2\ee}{m(G_a)R^{v(G_a)}} .
\]
Each group occurs in exactly $j!$ orders, even when types repeat,
since the members have distinct supports. We may thus sum this
bound over ordered lists and then drop disjointness. Using
\eqref{aux:count} for each list entry and putting $q=B_0/R$, we
bound the left side of \eqref{aux:row} by
\[
          2\sum_{b\ge1} C_0^b q^b
            \sum_{j\ge0}\left(2\ee\sum_{a\ge1}C_1^a q^a\right)^j .
\]
This proves the claim.

\subsubsection{Two ways to expose one group}
We will use the same elementary observation twice. To count collections
using a vertex, expose the unique group through it. To count collections
with a distinguished occupied position, expose the group using that
position. In both cases what remains is the same sum on fewer vertices.

\begin{proof}[Proof of Lemma~\ref{transfer}]
Treat the vertices as bin $0$ of size $m_0=n$ and put $\lambda_0=1$.
For each group $\gamma$ set $x_0(\gamma)=b(\gamma)$, and for the
other bins use the packing counts in \eqref{eq:add}.
For a collection $\Gamma$ of vertex-disjoint groups write
$x_i(\Gamma)=\sum_{\gamma\in\Gamma}x_i(\gamma)$.
For any vector $s$ of nonnegative integers put
$h(s)=\sum_{i\ge0}\lambda_i s_i$. Since $x_i(\gamma)\le b(\gamma)$,
\begin{equation}\label{eq:cost}
              h(x(\gamma))\le 2b(\gamma).
\end{equation}

Fix $B_0=\exp(8+\eta)$ in \eqref{aux:row}, and write
$a_\gamma=|z_\gamma|B_0^{b(\gamma)}$.
Besides the bound on the sum through a vertex we need the bound
with one position counted. In every bin,
\begin{equation}\label{eq:slotrow}
           \sum_\gamma x_i(\gamma)a_\gamma\le
                  (\eta/2)\lambda_i m_i .
\end{equation}
In bin $0$ sum \eqref{aux:row} over all vertices. In bin $i>0$
sum it over $D_i$, using $x_i(\gamma)\le|V(\gamma)\cap D_i|$
from \eqref{eq:hit} and disjointness within the group.

For $U\subseteq V(H)$ let $s_i$ positions in bin $i$ be already
used. We allow $s_0+|U|\le n$ and
$s_i+\nu_i(H[U])\le\nu_i$ for each $i>0$, where $H[U]$ retains
the coordinates supported in $U$. Define
\[
 Z(U;s)=\sum_{\Gamma}\prod_{\gamma\in\Gamma}z_\gamma
           \prod_{i\ge0}A_{m_i}(s_i+x_i(\Gamma)),\qquad
 Z(U)=Z(U;0),
\]
summing over disjoint groups supported in $U$, including the empty
collection. The grouping formula gives $Z(V(H))$ equal to the
right side of \eqref{eq:identity}. If we require the collection
to contain a fixed group $\gamma$ supported in $U$, its contribution is
\begin{equation}\label{eq:onegroup}
      Z_\gamma(U;s)=z_\gamma Z(U\setminus V(\gamma);s+x(\gamma)).
\end{equation}
The new vector is allowed since a packing on the remaining vertices
can be combined with one inside $\gamma$.

We prove simultaneously by induction on $|U|$ that
\begin{equation}\label{reserve:ind}
 Z(U)\ge\ee^{-\eta}Z(U\setminus\{u\})\quad(u\in U),\qquad
 |Z(U;s)|\le \ee^{4h(s)}Z(U).
\end{equation}
The second inequality is needed because deleting a group leaves
some positions already used. The first gives the desired lower
bound by iteration from $Z(\varnothing)=1$.

\smallskip\noindent\textit{Deleting a vertex.}
For $u\in U$, the difference $Z(U)-Z(U\setminus\{u\})$ is the
sum of $Z_\gamma(U;0)$ over groups through $u$ supported in $U$.
By \eqref{eq:onegroup} and the second induction bound on a smaller
set, the cost of the used positions is at most $\ee^{8b(\gamma)}$
by \eqref{eq:cost}. Starting from $U\setminus\{u\}$, deletion of
the remaining vertices of $\gamma$ costs at most $\ee^{\eta b(\gamma)}$.
Consequently
\[
 |Z(U)-Z(U\setminus\{u\})|
       \le Z(U\setminus\{u\})\sum_{\gamma\ni u}a_\gamma
       \le(\eta/2)Z(U\setminus\{u\}).
\]
The weights are real and $1-\eta/2\ge\ee^{-\eta}$, so we have
proved the first assertion at the current size. We can now start
deletions at $U$ itself. The same argument with any allowed $s$
gives
\begin{equation}\label{eq:onecost}
 |Z_\gamma(U;s)|\le a_\gamma\,\ee^{4h(s)} Z(U).
\end{equation}
Here the second induction bound was used only on the smaller set
$U\setminus V(\gamma)$.

\smallskip\noindent\textit{Changing the number of used positions.}
The entire calculation rests on
$(m-j+1)A_m(j)=m A_m(j-1)$. If $s_i>0$, apply this identity
with $j=s_i+x_i(\Gamma)$ to each summand. Moving the term with
$x_i(\Gamma)$ to the other side gives
\begin{equation}\label{eq:occupancy}
 (m_i-s_i+1) Z(U;s)=m_i Z(U;s-e_i)
          +\sum_{\gamma:\,V(\gamma)\subseteq U}x_i(\gamma)Z_\gamma(U;s),
\end{equation}
where $e_i$ is the $i$th unit vector. Indeed a collection is counted
$x_i(\Gamma)$ times by distinguishing one of the positions it uses.

For this fixed $U$ induct on $\sum_i s_i$ from the trivial case
$s=0$. Suppose first that $s_0<n/2$. Choose any $i$ with $s_i>0$.
Use the bound for $s-e_i$ in \eqref{eq:occupancy}, and
\eqref{eq:onecost} and \eqref{eq:slotrow} for the last sum. Then
\[
 \frac{|Z(U;s)|}{\ee^{4h(s)}Z(U)}
 \le\frac{\ee^{-4\lambda_i}+(\eta/2)\lambda_i}
          {1-(s_i-1)/m_i}\le1.
\]
For $i>0$ the denominator is at least $1-\lambda_i$.
For $0\le x\le1/4$ we have
$\ee^{-4x}\le 1/(1+4x)\le1-2x$. For $i=0$ the denominator
is at least $1/2$ and $\lambda_0=1$. This proves the inequality
in both cases.

\smallskip\noindent\textit{When at least half the vertices are used.}
Here the allowed factor $\ee^{4s_0}$ is so large that absolute
values suffice. We have $A_n(j)\le A_n(n)=n^n/n!\le\ee^n$ for $j\le n$.
For $i>0$, the argument $j=s_i+x_i(\Gamma)$ satisfies $j\le\nu_i\le\lambda_i m_i$, so
$A_{m_i}(j)\le(1-\lambda_i)^{-j}\le\ee^{2\lambda_i j}$.
Dropping disjointness after taking these bounds yields
\[
 |Z(U;s)|\le \exp\left(n+2\sum_{i>0}\lambda_i s_i\right)
    \prod_{\gamma:\, V(\gamma)\subseteq U}
             (1+|z_\gamma|\ee^{2b(\gamma)})
 \le\exp\left(n+2\sum_{i>0}\lambda_i s_i+\eta |U|\right).
\]
Indeed $\sum_{i>0}\lambda_i x_i(\gamma)\le b(\gamma)$, and
summing \eqref{aux:row} over $U$ bounds the product.
Since $Z(U)\ge\ee^{-\eta|U|}$ and $4s_0\ge2n$, this proves the
second assertion also in this range. The argument includes
$U=\varnothing$, completing both inductions.
\end{proof}

\subsection{One event for all targets}\label{momsec}
We prove Lemma~\ref{lem:nonvanishing}. The key is to take moments
of a product in which many coefficients vanish identically. The
packing test \eqref{packcheck} controls overlaps in this product.
The type test \eqref{typecheck} will allow us to sum the resulting
coefficient bounds over all types.

\subsubsection{Why take a product?}
For a single input, $\EE Q(z)=1$ identically. This tells us little
about a typical host. For two inputs we can extract second moments.
If $P(x)=1+\sum_{j\ge1} b_j x^j$ has real random coefficients, then
\[
                 [x^j y^j]\EE[P(x)P(y)]=\EE b_j^2 .
\]
For example, suppose $|\EE[P(x)P(y)]-1|\le\epsilon$ for $|x|,|y|\le2$.
Averaging on the two circles gives $\EE b_j^2\le\epsilon\,4^{-j}$
for $j\ge1$. Thus
\[
       \EE\sup_{|x|\le1}|P(x)-1|
          \le\sum_{j\ge1}\EE|b_j|\le\sqrt{\epsilon}.
\]
With probability at least $1-\sqrt{\epsilon}$, $P$ and all its
factors have no zeros on the unit disc.

The useful freedom is to take $Q$ as \emph{one factor} of $P$.
We choose the others to cancel the low degrees, which might otherwise
make the second moment large. With many variables we will also need
higher moments to cover all coefficients at once.

\subsubsection{Making the first degrees vanish}
The identity $f(w)f(-w)=1+O(w^2)$ holds for every polynomial $f$ with $f(0)=1$.
We want an analogous product that keeps $m$ copies of $f(w)$
and cancels all degrees up to $m$. Consider the probability of
at most $m$ heads in $2m$ tosses of a coin with head probability $t$,
viewed as a polynomial
\[
          B(t)=\sum_{j=0}^m \binom{2m}{j}t^j(1-t)^{2m-j}.
\]
Every term has at least $m$ tails, so $(1-t)^m$ divides $B(t)$.
Every term of $1-B(t)$ has at least $m+1$ heads. Hence
\[
         B(t)=(1-t)^m\prod_{a=1}^m(1-\zeta_a t)=1+O(t^{m+1}).
\]
The multipliers are closed under conjugation. They satisfy
$|\zeta_a|\le8$ since for $|t|\le1/8$ the complementary sum gives
$|1-B(t)|\le 4^m 8^{-m-1}(9/8)^m<1$.

For any polynomial $f$ with $f(0)=1$, write
$f(w)=\prod_j(1-\alpha_j w)$. Then
\begin{equation}\label{eq:cancel}
 f(w)^m\prod_{a=1}^m f(\zeta_a w)
             =\prod_j B(\alpha_j w)=1+O(w^{m+1}).
\end{equation}
This holds for every realisation of a random polynomial.

\subsubsection{Marking one object in the expected product}
For a series $f(w)=\sum_{j\ge0}f_jw^j$ write
\[
                    \|f\|_\theta=\sum_{j\ge0}|f_j|\theta^j .
\]
This sum may be infinite. Multiplying series gives
$\|fg\|_\theta\le\|f\|_\theta\|g\|_\theta$.
We use only formal division by series with constant term one.
The geometric series gives
$\|(1+f)^{-1}\|_\theta\le(1-\|f\|_\theta)^{-1}$
when $f_0=0$ and $\|f\|_\theta<1$.

For any polynomial $D(w)$ with $D(0)=1$ form
\[
                       J_D(w)=\frac{wD'(w)}{D(w)} .
\]
The numerator marks one of the $j$ factors of $w$ in a term of
degree $j$. In Section~\ref{sec:overlap} we shall see why division
by $D$ makes this a local count. Now suppose $D(w)=1+O(w^{m+1})$.
Then $J_D$ has no terms of degrees $0,\ldots,m$, since formal
division cannot introduce a lower degree. Hence for $\Theta>1$,
\begin{equation}\label{eq:marked}
 \begin{aligned}
 (m+1)\|D-1\|_1
  &\le\|wD'\|_1=\|D J_D\|_1\\
  &\le(1+\|D-1\|_1)\,\Theta^{-(m+1)}\|J_D\|_\Theta.
 \end{aligned}
\end{equation}
Thus a polynomial bound on the marked sum suffices if $\Theta^m$
is large. The gain comes entirely from the missing degrees.

Choose the parameters for Theorem~\ref{ptc} as follows.
\[
  m=\lceil 20(A+5)\ell/k\rceil,\qquad
  M=4km,\qquad \Theta=N^{k/(2\ell)} .
\]
Then $M=O_A(\ell)$ and $\Theta^m\ge N^{10(A+5)}$.
Write
$\omega_a=\sqrt{\pi_a/q_a}$ and
$\omega(F)=\sqrt{\pi(F)/q(F)}=\prod_a\omega_a^{c_a}$.
Since $1+g(s)\le b$, the packing test \eqref{packcheck} gives,
for a fixed $C_*>1$,
\begin{equation}\label{eq:packinternal}
       \Theta^2 M^{1+g(s)}\nu_s\le C_*^b n^b q(s).
\end{equation}

Call the $M$ copies of $Q$ \emph{colours}. All use the same
random host. For each colour $c$ and type $F$, our input
$u_{c,F}(w)$ is a complex multiple of $w$ or $w^{m+1}$, possibly
zero. The next lemma is the only estimate we need about the host.

\begin{lemma}[Marked sum]\label{product}
Fix $R_*>1$ and take the multiplier $L$ in Theorem~\ref{ptc}
sufficiently large. Suppose \eqref{eq:packinternal} holds and
\begin{equation}\label{eq:product}
   \sum_{F\in\cF}\frac{|u_{c,F}(\Theta)|}
      {m(F)R_*^{v(F)}\omega(F)}\le\Theta
                  \qquad\text{for each colour }c.
\end{equation}
Then for $D(w)=\EE\prod_{c=1}^M Q(u_c(w))$ we have
\[
                      \|J_D\|_\Theta=O\big((m+1)MN\big).
\]
\end{lemma}

We prove the lemma in Section~\ref{sec:overlap}. When the first
$m$ degrees of $D-1$ vanish, \eqref{eq:marked} now yields
\begin{equation}\label{eq:close}
      |D(1)-1|\le\|D-1\|_1\le N^{-2A-6}
\end{equation}
for large $N$. Indeed the coefficient of $1+\|D-1\|_1$ after
division by $m+1$ is $O(MN\Theta^{-m-1})=o(1)$.

\subsubsection{Two moment orders from the same product}

Rescale the variables to give the ball $\DD(R)$ radius one.
Write $r_F=m(F)R^{v(F)}$ and put
\[
       q(x,y)=Q\big((r_F x_F)_{F\in\cF_{\rm s}},
                     (r_F y_F)_{F\in\cF_{\rm l}}\big),
       \qquad q_0(x)=q(x,0).
\]
Here $x$ indexes small types and $y$ indexes large types.
If the type test \eqref{typecheck} already holds with exponent
$k$ throughout, one can include all types in the small list and
omit $y$ throughout the proof. This applies at the planar endpoint.

We give the large variables separate inputs in the $m$ identical
copies of the small part. For $\alpha=1,\ldots,2k$ choose a vector
$x_\alpha$ and for $i=1,\ldots,m$ choose a vector $y_{\alpha i}$.
Form the single polynomial
\begin{equation}\label{eq:momentD}
 D(w)=\EE\prod_{\alpha=1}^{2k}
 \left[\prod_{i=1}^m q(w x_\alpha,w^{m+1}y_{\alpha i})
       \prod_{a=1}^m q_0(\zeta_a w x_\alpha)\right].
\end{equation}
In degrees at most $m$ we may set every $y_{\alpha i}$ to zero.
Equation~\eqref{eq:cancel}, applied to $f(w)=q_0(w x_\alpha)$,
then gives $D(w)=1+O(w^{m+1})$. The point of the power $m+1$
is that we lose no cancellation when we introduce the large types.

Let $T>1$ be a sufficiently large fixed number. Suppose the inputs
satisfy
\begin{equation}\label{eq:input}
  \sum_{F\in\cF_{\rm s}}\frac{|x_{\alpha,F}|}{T^{v(F)}\omega(F)}\le1,
  \qquad
  \sum_{F\in\cF_{\rm l}}\frac{|y_{\alpha i,F}|}{T^{v(F)}\omega(F)}\le1.
\end{equation}
For large types we have
\[
       \Theta^{m+1}\le\Theta N^{10(A+5)+1}
              \le\Theta\exp\big((10(A+5)+1)v(F)\big)
                 \qquad(F\in\cF_{\rm l}),
\]
by the choice of $m$, $k\le\ell$ and $v(F)>\log N$. Thus a
fixed $R_*=16RT\exp(10(A+5)+1)$ suffices in \eqref{eq:product}
for every colour. It pays for both sums in \eqref{eq:input}
and the factors $|\zeta_a|\le8$. Thus \eqref{eq:close} holds
uniformly for the inputs in \eqref{eq:input}.

\subsubsection{Reading off the coefficients}
For a word $\mathbf g$ of $r$ large types, write
\[
 q_{\mathbf g}(x)=\frac1{r!}\partial_{\mathbf g}^{\,y}q(x,0),
 \qquad
 P_{\mathbf g}(x)=q_{\mathbf g}(x)^m\prod_{a=1}^m q_0(\zeta_a x).
\]
Here the superscript $y$ means that we differentiate in the large
variables before setting them to zero. The empty word gives
$q_{\varnothing}=q_0$. Every $P_{\mathbf g}$ has real coefficients
because the multiset of multipliers is closed under conjugation.
For a word $\mathbf f$ of $j$ small types let
\[
       b_{\mathbf f,\mathbf g}
                 =\frac1{j!}\partial_{\mathbf f} P_{\mathbf g}(0).
\]
We have $b_{\varnothing,\varnothing}=1$.

The following is the reason the same product handles two different
numbers of types. In $D(1)$ apply $\partial_{\mathbf g}/r!$ in
\emph{each} $y_{\alpha i}$ and then set all those variables to zero.
In bracket $\alpha$ this gives $P_{\mathbf g}(x_\alpha)$. Now apply
$\partial_{\mathbf f}/j!$ separately in each $x_\alpha$ at zero.
The result is $\EE b_{\mathbf f,\mathbf g}^{2k}$. Thus we have
taken the same small derivative $2k$ times and the same large
derivative $2km$ times. To illustrate the algebra, take $m=2$ and
$\mathbf g=(G)$. The first two factors in a bracket give
$(\partial_{y_G}q(x_\alpha,0))^2$. A shared variable could have
put both derivatives on the first factor.

Unless both words are empty we obtain the same result from
$D(1)-1$. Apply \eqref{aux:cauchy} simultaneously in the separate
inputs of \eqref{eq:input}, using \eqref{eq:close}. This yields
\begin{equation}\label{eq:diag}
 \EE |b_{\mathbf f,\mathbf g}|^{2k}
 \le N^{-2A-6}
   \prod_{F\in\mathbf f}\left(\frac{\ee}{T^{v(F)}\omega(F)}\right)^{2k}
   \prod_{G\in\mathbf g}\left(\frac{\ee}{T^{v(G)}\omega(G)}\right)^{2km}.
\end{equation}
Products over words count each letter with its multiplicity.

\subsubsection{Summing over types and returning to the host}
We may choose $T$ so large that
\begin{equation}\label{eq:letters}
 \sum_{F\in\cF_{\rm s}}\left(\frac{2\ee}{T^{v(F)}\omega(F)}\right)^{2k}
 \le\tfrac12,\qquad
 \sum_{G\in\cF_{\rm l}}\left(\frac{8\ee}{T^{v(G)}\omega(G)}\right)^{2km}
 \le\tfrac12 .
\end{equation}
Both bounds follow from the same type test \eqref{typecheck}.
Indeed $\omega(F)^{-2}=q(F)/\pi(F)$, and $km\ge\ell$ in the
second sum. Taking $T\ge16\ee C^2$ makes each summand at most
$1/(2C)$ times the corresponding summand of that test.

Markov's inequality in \eqref{eq:diag} and a union bound give,
simultaneously for all pairs of words other than the empty pair,
\begin{equation}\label{eq:coeffevent}
                |b_{\mathbf f,\mathbf g}|
                       \le \tfrac14\,2^{-j}8^{-rm}
\end{equation}
except with probability at most $4\cdot4^{2k}N^{-2A-6}\le N^{-A}$.
Indeed, summing a product over words of a given length raises
the corresponding sum in \eqref{eq:letters} to that length.
Each of the two geometric sums over lengths is at most two.

Finally, on $\|x\|_1\le1$ the sum of $|x_{F_1}\cdots x_{F_j}|$
over all words of length $j$ is at most one. Taylor's formula
sums exactly over these words with coefficients
$b_{\mathbf f,\mathbf g}$, since a monomial with multiplicities
$a_F$ occurs in $j!/\prod_F a_F!$ words. Hence \eqref{eq:coeffevent} gives
\[
 |P_{\varnothing}(x)-1|\le\tfrac14,\qquad
 |P_{\mathbf g}(x)|\le\tfrac12\,8^{-rm}\quad(r>0).
\]
In particular $q_0(x)\ne0$. Dividing the two products and taking
$m$th roots gives $|q_{\mathbf g}(x)/q_0(x)|\le8^{-r}$.
Taylor expansion in the large variables now shows that, for
$\|y\|_1\le1$,
\[
 \left|\frac{q(x,y)}{q_0(x)}-1\right|
               \le\sum_{r\ge1}8^{-r}\|y\|_1^r\le1/7.
\]

This proves nonvanishing on the ball $\|x\|_1+\|y\|_1\le1$, and
hence on $\DD(R)$ in the original variables. This establishes
Lemma~\ref{lem:nonvanishing} subject to Lemma~\ref{product}.

\subsection{Counting overlaps}\label{sec:overlap}

We prove Lemma~\ref{product}. The product defining $D(w)$ uses
$M$ packings in the same host. We first explain how to count
a marked term by looking at the copies connected to the mark.
We then bound their total contribution. All estimates are uniform
in the inputs satisfying \eqref{eq:product}.

\subsubsection{When two copies interact}

An object consists of a colour $c$, a type $F$, an injection
$\phi$ and, for every bin $i$, an ordered choice of $h_{iF}$
distinct positions.
Its contribution is
\[
       u_{c,F}(w)n^{-v(F)}Y_{\phi F}\prod_i m_i^{-h_{iF}}.
\]
Positions and vertex images must be disjoint within each colour.
The random coordinates are common to all colours.

For any term of the product join objects that share a random
coordinate. Call each connected component a \emph{state}. Its
weight $z_\sigma(w)$ is the expectation of the product of the
contributions of its objects. Its volume $V_\sigma$ is the sum
of their orders. Each weight is a monomial, so
$\|z_\sigma\|_\Theta=|z_\sigma(\Theta)|$. All within-colour
packing restrictions hold inside a state.

Consider the following three kinds of items used by a state.
\begin{enumerate}
 \item A vertex together with its colour.
 \item A physical random coordinate, regardless of colour.
 \item A position in a bin together with its colour.
\end{enumerate}
Two states can occur together exactly when their sets of items
are disjoint. Sharing an item of the first or third kind violates
the packing rule. Sharing a random coordinate would join them into
a single state. Thus two ordinary edges in different colours can
meet at a vertex, whereas two copies of the same edge belong to
a common state.

A collection of disjoint states gives a unique term by taking
their union. Expectations factor across the states, since their
random coordinates are disjoint. We obtain the packing sum
\begin{equation}\label{eq:state}
              D(w)=\sum_{I\ {\rm disjoint}}\prod_{\sigma\in I} z_\sigma(w).
\end{equation}
A related second-moment calculation for a reweighted independence
polynomial appears in Koehler and Leung~\cite[Section~8]{KL}.
Here a single object can use many independent random coordinates.

\subsubsection{Deleting the state containing the mark}
The main counting step is the following bound.
\begin{lemma}[Local sums]\label{volume}
For any fixed $H>1$ we can take $L$ so large that for every
prescribed item the sum of $|z_\sigma(\Theta)|$ over states of
volume $V$ using that item is at most $H^{-V}$. For a position
in a bin of order $b$ the sum is zero if $V<b$.
\end{lemma}

\begin{proof}[Proof of Lemma~\ref{product} from Lemma~\ref{volume}]
Let $S_\sigma$ be the items of $\sigma$ and let $Z(U)$ denote the
sum in \eqref{eq:state} restricted to states supported in $U$.
Every $Z(U)$ has constant term one. For the full item set
$\mathcal U$ we have $Z(\mathcal U)=D$. Discard zero
weights and denote by $d_\sigma$ the degree of $z_\sigma(w)$.
Marking one power of $w$ selects one state, giving
\begin{equation}\label{eq:markstate}
 J_D(w)=\sum_\sigma d_\sigma z_\sigma(w)
              \frac{Z(\mathcal U\setminus S_\sigma)}{Z(\mathcal U)} .
\end{equation}
Indeed the marked state has $d_\sigma$ possible marks, and the
others may use any remaining items.

For example, take a host on two vertices, with two active colours
whose factors after rescaling are $1+wY$ and $1-wY$ for the same
centred edge variable $Y$. The singletons have zero expectation.
The surviving terms using the edge have total weight $-aw^2$ for
$a=\EE Y^2$. Either object may carry the mark. Removing both
leaves the empty packing, so \eqref{eq:markstate} gives
$J_D=-2aw^2/(1-aw^2)$.

In general we must bound the cost of deleting $S_\sigma$.
Give a vertex or coordinate item cost $\delta$, and a position
of order $b$ cost $\delta 2^{-b}$. Write $c_x$ for the cost of
item $x$. A state of volume $V$ uses at most $V$ vertex items,
$dV$ coordinates and at most $V$ positions of each profile, since
$\nu_i(F)\le v(F)$. Hence for sufficiently small $\delta\in(0,1)$
\[
 \sum_{x\in S_\sigma} c_x\le
 \delta V\left(1+d+\sum_{b\ge1}(db+1)^{|\mathcal T|}2^{-b}\right)
             \le V.
\]
Choose $H$ large in Lemma~\ref{volume}. Summing its geometric
bound over $V$, starting at $b$ for a position of order $b$, gives
\begin{equation}\label{eq:localsum}
    \sum_{\sigma:\,x\in S_\sigma}\|z_\sigma\|_\Theta\ee^{V_\sigma}
                        \le c_x/2 .
\end{equation}

We now apply the deletion argument of Section~\ref{sec:deletion}
to the weighted packing sum \eqref{eq:state}. Here we need a bound
on a ratio of formal series, in the spirit of Dobrushin's induction
\cite{Dob,ScSo}. We claim that
\[
       \left\|\frac{Z(U\setminus\{x\})}{Z(U)}\right\|_\Theta
                      \le \ee^{c_x}\qquad(x\in U).
\]
Induct on $|U|$, starting with $Z(\varnothing)=1$.
Separate the collections avoiding $x$ from the others to get
\[
 \frac{Z(U)}{Z(U\setminus\{x\})}-1
   =\sum_{\sigma:\,x\in S_\sigma\subseteq U}
        z_\sigma(w)\frac{Z(U\setminus S_\sigma)}{Z(U\setminus\{x\})}.
\]
Delete the other items of $\sigma$ one at a time. By induction
the ratio on the right has norm at most $\ee^{V_\sigma}$.
By \eqref{eq:localsum} the left side has norm at most $c_x/2$.
Writing the ratio on the left as $1+f$, the geometric series gives
$\|(1+f)^{-1}\|_\Theta\le(1-c_x/2)^{-1}\le\ee^{c_x}$, as claimed.

It remains to sum over possible marks. Let $\mathcal B$ be the
positions in single-coordinate bins, with their colours. We have
$|\mathcal B|=O(MN)$ by \eqref{eq:degree}. Each object uses its
own such position and contributes at most $m+1$ powers of $w$.
Thus $d_\sigma\le(m+1)|\mathcal B\cap S_\sigma|$. Applying the
deletion bound in \eqref{eq:markstate} and then \eqref{eq:localsum},
\[
 \|J_D\|_\Theta\le (m+1)
   \sum_{x\in\mathcal B}\ \sum_{\sigma:\,x\in S_\sigma}
               \|z_\sigma\|_\Theta\ee^{V_\sigma}=O((m+1)MN).
\]
This explains why the bound involves $N$ even for $n\gg N$.
\end{proof}

\subsubsection{What centring buys}
We now prove Lemma~\ref{volume}. Fix the volume $V$ and evaluate
all weights at $\Theta$. In a state of nonzero weight each
physical coordinate $f$ used by the state occurs $j_f\ge2$ times, since $\EE Y_f=0$.
In particular there are at least two objects. Since all vertices
of every object belong to some coordinate, summing over the used
coordinates gives
\begin{equation}\label{eq:repetitions}
             \sum_f(j_f-1)\ge\tfrac12\sum_f j_f\ge V/(2r_*).
\end{equation}
Write $a$ for the type of $f$. A coordinate with $p_a=1$
would make the weight zero. For the others, $p_a\ge L\pi_a=L\omega_a^2 q_a$.
As $|\mathbf1_{\{f\ {\rm present}\}}-p_a|\le1$, the absolute
moment of order $j_f$ of this centred indicator is at most its
second moment, which is at most $p_a$. Consequently
\[
 \omega_a^{j_f}|\EE Y_f^{j_f}|
       \le \omega_a^{j_f}p_a^{1-j_f}
       \le L^{-(j_f-1)}q_a^{-(j_f-1)} .
\]
We used $j_f\le2(j_f-1)$ in the last step.

It therefore suffices to count states with the following simpler
weights and prove an upper bound $C_3^V$ independent of $L$.
\begin{itemize}
\item Replace $|u_{c,F}(\Theta)|$ by
$m(F)R_*^{v(F)}y_{c,F}$, where
\[
       y_{c,F}=\frac{|u_{c,F}(\Theta)|}{m(F)R_*^{v(F)}\omega(F)},
                    \qquad \sum_F y_{c,F}\le\Theta.
\]
\item In any order of exposure, the first occurrence of a coordinate
costs one and each later occurrence costs $1/q_a$. Keep the vertex
and position weights in \eqref{eq:Q}.
\end{itemize}
Indeed the omitted input factors multiply to $\prod_f\omega_{a(f)}^{j_f}$.
The absolute moment bound and \eqref{eq:repetitions} then supply a
factor $L^{-V/(2r_*)}$ on the completed state. We will impose no
multiplicity requirement during the exposure itself.

\subsubsection{Exploration by shared coordinates}
Root a state at an object witnessing the prescribed item.
Explore its objects by depth-first search. Fix an ordering of the
coordinates in each representative. At a coordinate $f$ of the
current object, if an unvisited object contains $f$, visit one
such object and finish its exploration before continuing.

The key observation is that each coordinate of an object starts
\emph{at most one} child. By the time the search returns from that
child, every object using $f$ has been visited, since they are
all neighbours of the child. Thus we can record the order of
each object in discovery order and the indices of the coordinates
that start children. The positive orders sum to $V$, and an object
of order $w$ has at most $dw$ indices. There are at most
$2^V 2^{dV}$ such records. The record determines the search tree
and the coordinate of each parent used to reach its child. If
several searches are possible it is harmless to count all of them.

Just before placing a child, its \emph{overlap} consists of the
coordinates of that child already present in the union of earlier
objects. The component containing the shared parent coordinate
is the \emph{anchored component}. The remaining components can be
anywhere in the earlier union. The following example is worth
keeping in mind. If only the first and last edges of a path of length at least three have appeared
and the parent supplied the first, we still have to choose an image
of the last edge from the whole union.

For a second example, suppose the overlap in an ordinary graph
consists of an edge and a disjoint triangle. Suppose the parent fixes the edge.
For the triangle we may first choose one edge anywhere in the
earlier union, in $O(V)$ ways. One more neighbour determines its
third vertex, in $O(M)$ ways by the degree bound. Repetition of
the three edges contributes $q_{\rm edge}^{-3}$, and their three
vertices contribute $n^{-3}$. Thus even before we know which
earlier objects supplied the triangle, its contribution is at most
\[
  O\left(\frac{VM}{n^3q_{\rm edge}^3}\right)
       =O\left(\frac{V}{M\nu_{(3,3)}}\right)
\]
by \eqref{eq:packinternal}. This can be large when triangles are rare.
The triangle components in the new copy $F$ are disjoint. Thus
each can be assigned a different one of the $\nu_{(3,3)}(F)$
triangle positions of that copy. We use this simple observation
to compensate for the factor $V/(M\nu_{(3,3)})$.

\subsubsection{Thinning the positions}
Here is a way to count all the extra components without recording
their profiles in advance. For this count alone, retain each
coloured position of profile $s$ and order $b$ independently
with probability
\[
        \rho_s=\left(1+\frac{V}{K^b M m_s}\right)^{-1}.
\]
All positions used by a state must survive. This helps with rare
profiles, since
\begin{equation}\label{eq:thinhelp}
                 \rho_s\,\frac{V}{M m_s}\le K^b .
\end{equation}
What is the price for insisting on survival? Even the probability
that \emph{all} positions survive is at least
\begin{equation}\label{eq:thinprice}
        \prod_s\rho_s^{M m_s}
          \ge\exp\left(-V\sum_s K^{-b(s)}\right)\ge\ee^{-V},
\end{equation}
where $b(s)$ is the order of $s$. We used $1+x\le\ee^x$ and
\eqref{eq:thin}. Thus a bound for the expected total weight of
surviving states costs at most a further $\ee^V$ for the original
sum. This extra randomness is used only to bound a sum of
nonnegative weights.

\subsubsection{Placing a child}
Fix a search record giving just the orders and the coordinates
that start children. Count extensions of a valid prefix in
discovery order. Validity here refers to the original search and
packing rules, before thinning. Within each colour all objects remain disjoint in
vertices and positions. Thus at any given vertex there are at most
$dM$ earlier coordinates. Each position of the new object is fresh, because
positions carry colours and cannot be reused within a colour.
Conditional on survival of the prefix, the sum of the assignment
weights for an object of type $F$, including survival, is therefore
at most
\[
                        \prod_s \rho_s^{\nu_s(F)} .
\]
Indeed, before thinning, these weights are the probabilities of
independent uniform choices. Constants in the
following bounds may depend on the fixed data and $R_*$, but are
independent of $L,n,N$ and of the family.

Consider an object of order $w$ and first fix its type $F$. There
are at most $2^{dw}$ choices for the subset of its coordinates that
constitute its overlap. Vertices outside that subset's supports
have at most $n$ choices each, cancelling their factors $1/n$.
For each overlap component of profile $s$ and order $b$, the
normalising factor, including the repeated coordinates, is
\[
                            \frac{1}{n^b q(s)} .
\]
Once the image of one coordinate of type $a$ in this component
is fixed, with all its roles, there are at most
\begin{equation}\label{eq:grow}
                       C_4^b M^{g(s)}
\end{equation}
extensions. Indeed, while there are vertices to place, choose
deterministically a coordinate meeting the placed vertices and
containing a new one. At a specified placed vertex there are at
most $dM$ earlier coordinates and at most $r_*!$ assignments of
roles for each. Each step adds a vertex and uses a new coordinate,
so there are at most $\min\{b-r_a,j(s)-1\}\le g(s)$ steps.
The images of the other coordinates are then determined. For
ordinary graphs this is just a spanning tree exploration starting
at the known edge.

\smallskip\noindent\textit{The anchored component.}
The parent coordinate is specified by the record. Choosing its
preimage in the child and matching roles costs at most a fixed
exponential in $w$. The anchored component lies in $F$,
so $\nu_s(F)\ge1$ and $m(F)\le m_s=K^b\nu_s$. Charging the factor $m(F)$
from the input here, \eqref{eq:grow} and \eqref{eq:packinternal} give
\begin{equation}\label{eq:anch}
        \frac{m(F) C_4^b M^{g(s)}}{n^b q(s)}
                    \le \frac{C_5^b}{M\Theta^2}.
\end{equation}
The factor $1/M$ pays for the colour of the child.

\smallskip\noindent\textit{Each further component.}
Fix its first coordinate in the representative. The image now
has at most $dV$ choices among earlier coordinates. The further
components of profile $s$ are disjoint
in the new copy $F$, so each can use one factor $\rho_s$ from the
assignment bound. This works even when several earlier objects
supply the same component. Matching the roles and applying
\eqref{eq:grow}, \eqref{eq:packinternal} and \eqref{eq:thinhelp},
we bound the contribution of this component by
\begin{equation}\label{eq:free}
 \rho_s\frac{C_6^b V M^{g(s)}}{n^b q(s)}
       \le C_7^b\,\rho_s\frac{V}{M m_s}\le (K C_7)^b .
\end{equation}
Here the fixed factor $K^b$ from $m_s=K^b\nu_s$ has already
been included in $C_7^b$ in the first inequality. We can ignore
any unused factors $\rho_s$.

The orders of all overlap components together are at most $w$.
Count their placements independently for an upper bound, and
sum the remaining input weights using
$\sum_{c,F}y_{c,F}\le M\Theta$. With \eqref{eq:anch} this gives
the uniform bound
\begin{equation}\label{eq:child}
         \text{conditional weight of a child of order }w
                         \ \le\ C_8^w\Theta^{-1}.
\end{equation}
This includes the choice of the overlap subset in $F$. We retain
only valid prefixes when continuing the search. Since the same
bound holds for each prefix, summing over the choices in
reverse discovery order multiplies the bounds.

\subsubsection{The first object}
It remains to count a root of order $w$. It has no overlap.
In all three cases the conditional sum is at most $C_9^w\Theta$.
We give the details because the bounds must hold uniformly even
for uncommon profiles.
\begin{itemize}
\item For a prescribed vertex in one colour, choose its preimage
in at most $w$ ways. Fixing its image saves $1/n$, which pays
for $m(F)\le n$. Sum $y_{c,F}$ over $F$.
\item For a prescribed physical coordinate of type $a$, choose
the coordinate in the root and its role assignment in at most
$dw\,r_*!$ ways. Fixing the images saves $n^{-r_a}$. For the
single-coordinate profile $s_a$ we have $g(s_a)=0$. Thus
\[
       M m(F)n^{-r_a}\le K^{r_a}M\nu_{s_a} n^{-r_a}
                    \le(KC_*)^{r_a}q_a\Theta^{-2}.
\]
This pays also for summing over the $M$ colours.
\item For a prescribed position of profile $s$ of order $b$ in a
given colour, the sum of the assignment probabilities is at most
$h_{sF}/m_s$. If positive, $w\ge b$, $m(F)\le m_s$ and
$h_{sF}\le w$. This gives the claimed bound.
\end{itemize}

\begin{proof}[Completion of the proof of Lemma~\ref{volume}]
Every contributing state has at least one child of the root.
Thus the factor $\Theta$ at the root is cancelled by one of the
factors $\Theta^{-1}$ in \eqref{eq:child}. Multiplying the
bounds, summing over the search records and paying the factor
$\ee^V$ in \eqref{eq:thinprice} costs at most $C_3^V$ for a
fixed $C_3$. By \eqref{eq:repetitions} the total
absolute weight is at most $(C_3 L^{-1/(2r_*)})^V$.
Taking $L$ sufficiently large proves Lemma~\ref{volume}.
\end{proof}

The deletion argument now gives Lemma~\ref{product}, completing
the proof of Lemma~\ref{lem:nonvanishing} and hence of
Theorem~\ref{ptc}. To see the order of the choices, first fix the
bin constant $K$ and the radius $R$ from Lemma~\ref{transfer}.
The type bounds determine $T$ and hence $R_*$ in
Lemma~\ref{product}. We then choose the local bound $H$ and finally
$L$. All these choices depend only on $A$ and the fixed data of
Theorem~\ref{ptc}.

\section{Concluding remarks}\label{sec:concluding}

In this section we collect several consequences of our results and the polynomial transfer method.
\subsection{Consequences of the packing formula}
Consider a family $\cH$ of graphs on at most $n$ vertices of maximum
degree at most $D$. For a connected graph $F$ with an edge, recall
that $\nu_F$ is the largest number of vertex-disjoint copies of $F$
in any one member. Write $Q_0$ for the maximum in
\eqref{eq:packparam}. Theorem~\ref{main} gives the following two
consequences.

\begin{corollary}[A packing formula for arbitrary families]\label{packform}
For any such family containing a graph with an edge, $n\ge2$, put
\[
 \kappa_n=\max_{\substack{F\ \mathrm{connected}\\e(F)>0,\ \nu_F>0}}
             \frac{e(F)}{v(F)-\log_n\nu_F}.
\]
Then
\[
      \tfrac12 n^{-1/\kappa_n}\le p_c(\cH,n)
                    \le C_D n^{-1/\kappa_n}\log n.
\]
\end{corollary}
\begin{proof}
Here $Q_0=n^{-1/\kappa_n}$. For a maximiser $F$, universality
requires at least $\nu_F$ physical copies in the host. Their expected
number is at most $n^{v(F)}p^{e(F)}$, so Markov's inequality gives
probability at most $(p/Q_0)^{e(F)}$. The upper bound follows from
\eqref{eq:packparam} and Theorem~\ref{main}.
\end{proof}

For example, a single $K_4$ with isolates and a largest packing of
$K_4$'s have the same maximum $1$-density but graphic thresholds of
orders $n^{-2/3}$ and $n^{-1/2}$, respectively. The position of the
maximum in \eqref{eq:individual} also matters. Take a family of two
targets, one $K_4$ and a matching of size $\lfloor n/2\rfloor$.
The matching has graphic threshold of order $1/n$, so
Theorem~\ref{main} gives
\[
 p_c(\cH,n)\asymp\max\{n^{-2/3},n^{-1}\log n\}=n^{-2/3}
\]
for large $n$. Taking the maxima of the two factors separately would
lose a factor of order $\log n$.

The bound $\nu_F\le n$ already gives a useful consequence.

\begin{corollary}[Universality under a $1$-density bound]\label{one}
Fix $D\ge2$, $\rho\ge1$ and $A>0$. At $p\ge C_{D,A}n^{-1/\rho}\log n$,
with probability at least $1-n^{-A}$, $G(n,p)$ contains all graphs
$H$ of order at most $n$ with $\Delta(H)\le D$ and
$m_1(H)=\max_{J\subseteq H,\ v(J)\ge2}d_1(J)\le\rho$.
\end{corollary}
\begin{proof}
For every connected test $F$ with an edge we have
$(\nu_F/n^{v(F)})^{1/e(F)}\le n^{-1/\rho}$. Use
\eqref{eq:packparam} and Theorem~\ref{main}.
\end{proof}

For a class $\mathcal A$ as in Corollary~\ref{mono}, the comparison
simplifies further if $\mathcal A$ is closed under disjoint unions.
In this case $\nu_F(\mathcal A_n)=\lfloor n/v(F)\rfloor$ for every
connected member of order between $2$ and $n$. Thus, for large $n$,
\eqref{eq:packparam} gives
\begin{equation}\label{eq:rhon}
 \pE(\mathcal A_n,n)\asymp_D n^{-1/\rho_n},\qquad
 \rho_n=\max_{\substack{F\in\mathcal A\ \mathrm{connected}\\
                        2\le v(F)\le n}}d_1(F),
\end{equation}
since $\lfloor n/v(F)\rfloor\ge n/(2v(F))$ and
$(2v(F))^{1/e(F)}\le4$.

\subsection{When is a logarithm necessary?}
At $p=n^{-1/t}$ the expected number of copies of a fixed graph $F$
with an edge is of order $n^{v(F)-e(F)/t}$. This is linear precisely
when $d_1(F)=t$. In that case multiplying $p$ by
$(\log n)^{1/e(F)}$ raises the expected number of copies through
a given vertex from constant to logarithmic order. The need to
cover almost every vertex accounts for the logarithm in
Corollary~\ref{mono}.

For example, take the subgraphs of disjoint unions of copies
of the bow tie, two triangles sharing one vertex, and allow isolates.
A triangle and the entire bow tie both have $1$-density $3/2$.
The exponent of $\log n$ is $1/3$, even though the larger graph has six edges.

\smallskip\noindent\textit{Overlapping witnesses.}
The lower bound argument in Section~\ref{sec:mono-proof} also allows
overlapping witnesses of different types. Fix integers $r\ge2$ and
$h\ge1$ and a constant $\delta>0$. Suppose that in a padded target $H$
of maximum degree at most $D$, each vertex $v$ of a set $W$ of size
at least $n-n^{1-\delta}$ lies in a connected subgraph $F_v$ with
$r$ vertices and $h$ edges. Put
\[
 Y=\max_{\pi:V(H)\to[n]\ \mathrm{bijective}}
       |\{v\in W:\pi(F_v)\subseteq G(n,p)\}|.
\]
At $p=cn^{-(r-1)/h}(\log n)^{1/h}$ the same expectation bound gives
$\EE(n-Y)\ge n^{1-2Kc^h}$, now counting all connected types with
$r$ vertices and $h$ edges. Indeed, a host vertex in no such copy
cannot contribute to $Y$. Changing one exposure step affects at
most $\sum_{j=0}^{r-1}D^j$ witnesses for a fixed bijection, since
their centres lie within distance $r-1$ of the preimage of the
exposed vertex. The maximum inherits this bound. Choosing
$2Kc^h<\min\{\delta,1/2\}$ therefore gives $n-Y>n^{1-\delta}$ with
high probability, whereas an embedding would give $Y=|W|$.

\smallskip\noindent\textit{The effect of taking the closure.}
Let $B$ be the diamond ($K_4$ minus an edge). For large $n$ form
$H_n$ from
$k=\lfloor\sqrt n\rfloor$ disjoint diamonds, fill the remaining
positions with disjoint triangles and leave at most two isolates.
Universality for $H_n$ and its subgraphs is equivalent to containing
$H_n$. Its threshold has order $n^{-2/3}(\log n)^{1/3}$.

Indeed, the triangle components alone cover $n-O(\sqrt n)$ vertices,
so the lower bound follows from the packing argument in
Section~\ref{sec:mono-proof} with $F=K_3$ or by taking
$r=h=3$ and $\delta=1/3$ in the preceding observation.

For the upper bound, \eqref{eq:packparam} gives
\[
 q_n(kB)\asymp (k/n^4)^{1/5}\asymp n^{-7/10}.
\]
Every connected subgraph of $B$ with an edge has packing number
$O(k)$ in $kB$, and the proper ones have at most $1$, $3$ and $4$
edges on $2$, $3$ and $4$ vertices, respectively. Thus none gives
a larger order. By Theorem~\ref{main} we can first find the diamonds
with high probability in a layer of edge probability
$C n^{-7/10}\log n=o(n^{-2/3})$. Fix such a packing. On the remaining
$n-4k$ vertices an independent layer of edge probability
$C' n^{-2/3}(\log n)^{1/3}$ supplies the triangles with high
probability by Corollary~\ref{degree} with $D=2$.

Now close the family $\{H_n\}$ over all orders under taking subgraphs
and adjoining isolates. The diamond becomes repeatable, and every
connected member with an edge is a subgraph of $B$. Among these
graphs $B$ uniquely maximises both densities, giving $m_*=5/4$,
$\lambda=5/3$ and $h=5$. Corollary~\ref{mono} now gives threshold order
$n^{-3/5}(\log n)^{1/5}$.

\subsection{Bounded-degree graphs and bipartite graphs}
We now apply Corollary~\ref{mono} to the class of all graphs of
maximum degree at most $D$ and to its bipartite subclass.

\begin{proof}[Proof of Corollary~\ref{degree} from Corollary~\ref{mono}]
Every connected member with an edge is repeatable. We have $m_*=D/2$ by the
degree sum formula and the example $K_{D+1}$. At order $v\ge2$,
\[
              d_1(F)\le\min\left\{\frac v2,\frac{Dv}{2(v-1)}\right\}.
\]
The two bounds meet at $v=D+1$, where equality requires the complete
graph. Thus $\lambda=(D+1)/2>m_*$ and $h=\binom{D+1}{2}$.
Substitution gives the claimed scale. In particular, for $D=1$ we
have $\pE\asymp 1/n$ by \eqref{eq:packparam} and $p_c\asymp(\log n)/n$.
\end{proof}

The same calculation works for bipartite graphs. For $D\ge2$ and
$v\ge2$ the bound is now
\[
 d_1(F)\le \min\left\{\frac{v^2}{4(v-1)},\frac{Dv}{2(v-1)}\right\}.
\]
The first term increases with $v$ and the second decreases. They meet at
$v=2D$, with equality attained by $K_{D,D}$. Thus $m_*=D/2$,
$\lambda=D^2/(2D-1)$ and $h=D^2$. Corollary~\ref{mono} gives
threshold order $n^{-(2D-1)/D^2}(\log n)^{1/D^2}$. The discussion
after Corollary~5.6 of \cite{CMMR} predicts this power of $n$.

\subsection{Planar graphs}\label{sec:planar}
For $2\le D\le5$ the planar threshold follows from Corollary~\ref{mono}.
For $D\ge6$ the two densities coincide. We can still take $\ell$
constant in Theorem~\ref{ptc}. The number of connected planar types
grows at most exponentially in their order, and every such type $F$
with an edge satisfies $v(F)-1-e(F)/3\ge 2/3$. We first show how
these two bounds enter the criterion.

\begin{proposition}\label{logfree}
Fix $D,K,\alpha,\delta,A>0$. Let $\cH$ be a family of graphs of order
at most $n$ and maximum degree at most $D$. Suppose that among all
connected edge-bearing subgraphs of members, at most $K^b$ types have
order $b$ for each $b$, and every such subgraph $F$ satisfies
\[
                      v(F)-1-\alpha e(F)\ge\delta.
\]
Then $G(n,C n^{-\alpha})$ is $\cH$-universal with probability at least
$1-n^{-A}$ for a sufficiently large $C$ and all large $n$.
\end{proposition}

\begin{proof}
In Theorem~\ref{ptc} take $N=n$, $q_{\rm edge}=\pi_{\rm edge}
=n^{-\alpha}$, $k=1$ and $\ell=\max\{1,1/\delta\}$. Use
$C_0\ge\max\{2,\ell,\sqrt{2K}\}$ for the constant in the two tests.
Since $k_b\ge1$, the left side of \eqref{typecheck} is at most
$\sum_{b\ge2}(K/C_0^2)^b\le1/2$.
For any occurring profile $s=(b,e)$, connectivity gives $e\ge b-1$,
so $g(s)=b-2$. Also $\nu_s\le n/b$ by disjointness. As
$1/\ell\le\delta\le b-1-\alpha e$, we obtain
\[
 n^{1/\ell}\ell^{b-1}\nu_s
 \le \frac{\ell^{b-1}}{b}n^{1+1/\ell}
 \le C_0^b n^{b-\alpha e}.
\]
This is \eqref{packcheck}. Taking $C=L$ from Theorem~\ref{ptc}
proves the proposition.
\end{proof}

\begin{lemma}[Counting planar types]\label{lem:planar-types}
For each $b\ge2$ there are at most $4^{6b}$ isomorphism types of
connected simple planar graphs on $b$ vertices.
\end{lemma}
\begin{proof}
Draw such a graph with $e$ edges on the sphere and choose a spanning
tree $T$. A thin closed neighbourhood of $T$ is a disc. In the
complementary disc the edges outside $T$ form disjoint arcs with
distinct endpoints on the boundary. Each of the $e-b+1$ arcs splits
one region in two, so the drawing has $f=e-b+2$ faces. For $b\ge3$
each face has boundary length at least three, counting a bridge
twice. Indeed, a boundary of length two in a simple graph would
traverse a single edge in both directions with both ends of degree
one. Thus $3f\le2e$, giving $e\le3b-6$. For $b=2$ we have $e=1$.

Root $T$ at a corner and follow its contour once, starting just
before the endpoints in that corner. Write $D$ when traversing a
tree edge away from the root and $U$ on the return. Interleave
these letters with an opening or closing parenthesis at the first
or second endpoint of each arc, respectively.

To decode, start at the root. A $D$ creates a new child and moves
to it, and a $U$ returns to the parent. Each parenthesis records
an endpoint at the current vertex. Since the arcs do not cross,
each closing parenthesis matches the most recent unmatched opening
parenthesis. Joining the recorded vertices of each pair recovers
all remaining edges. Thus each word determines at most one graph
up to isomorphism. Its length is $2(b-1)+2(e-b+1)=2e<6b$, so
there are at most $\sum_{j=0}^{6b-1}4^j<4^{6b}$ possible words.
\end{proof}

\begin{proof}[Proof of Corollary~\ref{planar}]
For $D=2,3$ use the clique calculation, since $K_3$ and $K_4$ are
planar. For $D=4,5$ use the planar edge bound $e\le3v-6$ for a
connected simple planar graph on $v\ge3$ vertices. Combining this
with the degree bound gives
\[
 \frac{e}{v-1}\le\min\left\{3-\frac{3}{v-1},
                          \frac{Dv}{2(v-1)}\right\}.
\]
The increasing and decreasing bounds meet at $r=12/(6-D)$. For
$D=4$ the octahedral graph, obtained by joining two poles to a
four-cycle, gives equality. For $D=5$ take two pentagons with cyclic
vertices $x_i$ and $y_i$, join $x_i$ to $y_i,y_{i-1}$ across the
annulus, and put a pole adjacent to each entire pentagon on its
other side. This is the planar $5$-regular icosahedral graph. In both
cases $m_*=D/2$. The $1$-density maximum exceeds one, so $K_2$ cannot
attain it. Every maximiser has exactly $r$ vertices and $h=Dr/2$
edges. We get
\[
 \lambda=\frac{h}{r-1}>m_*,
 \qquad \frac1\lambda=\frac13+b_D,\qquad \frac1h=b_D.
\]
Corollary~\ref{mono} gives the planar scale up to degree five.
For $D\ge6$ use the third power of the path on $[n]$, joining two
vertices whose distance on the path is at most three. Starting with a
triangle, insert each new vertex in the face on the previous three
vertices and join it to them. This gives a planar graph of maximum
degree at most six with $3n-6$ edges for $n\ge3$. Together with the
planar edge bound it gives $m_*=\lambda=3$. At $p=c n^{-1/3}$,
$0<c<1$, the expected number of labelled embeddings is at most
$n!p^{3n-6}\le n^2c^{3n-6}=o(1)$.

Every connected subgraph $F$ with an edge is planar. For $v(F)\ge3$,
the bound $e(F)\le3v(F)-6$ gives $v(F)-1-e(F)/3\ge1$, while for
$F=K_2$ the difference is $2/3$. By Lemma~\ref{lem:planar-types}
we may take $K=4^6$ in Proposition~\ref{logfree}. With
$\alpha=1/3$ and $\delta=2/3$ this gives the upper bound
$C n^{-1/3}$ with success probability at least $1-n^{-A}$.
\end{proof}

\subsection{A lower bound on the number of embeddings}

For each fixed $\epsilon>0$, after adjusting the constants in
Theorem~\ref{ptc}, the same event of probability at least $1-N^{-A}$
gives, simultaneously for all targets,
\[
 \emb(H,G)\ge\exp(-\epsilon v_+(H))\,\EE\emb(H,G),
 \qquad \EE\emb(H,G)=n!\wt(H),
\]
where $v_+(H)$ counts the vertices in at least one prescribed
coordinate. Indeed, take $\eta=\min\{\epsilon,1/100\}$ in
Section~\ref{sec:target} and enlarge $R$ to obtain \eqref{aux:row}.
All subsequent estimates allow this fixed $R$. In \eqref{reserve:ind}
deletion of an unused vertex leaves $Z(U)$ unchanged, so only
$v_+(H)$ deletions incur a loss. Apply \eqref{eq:identity}.

\subsection{Further applications of polynomial transfer}\label{sec:further-applications}
In separate work, we use variants of polynomial transfer to establish
$D$-universality in pseudorandom graphs and to obtain new upper bounds
on the size Ramsey numbers of bounded-degree graphs.

A different choice of polynomial leads to a proof of the conjecture
of Campos and Cheng~\cite[Conjecture~1.3]{CC} on the probability that
a random vertex set in a hypergraph is independent.
Campos, Morris, Morris and Riordan~\cite[Theorem~5.3]{CMMR} showed
that a weaker form of this conjecture implies their Conjecture~5.1.
Corollary~\ref{one} proves the latter directly with a single logarithm
in place of $n^\epsilon$. We will present these further applications
elsewhere.

\subsection{Further questions}
For a family containing an edge, \eqref{eq:individual} leaves at
most a logarithmic gap between the graphic test and the median.
Corollary~\ref{mono} determines the power of the logarithm when
$\lambda>m_*$. The planar
application illustrates a different mechanism when these suprema
coincide. For example, for the class of all forests of maximum degree at
most $D\ge2$, one has $\lambda=m_*=1$. The test in
\eqref{eq:packparam} gives order $1/n$, whereas universality has
order $(\log n)/n$ by the matching lower bound and Theorem~\ref{main}.
For planar graphs with $D\ge6$, the two orders agree. When
$m_*=\lambda$ and the class is closed under disjoint unions, which
classes have $p_c(\mathcal A_n,n)$ of order $n^{-1/\rho_n}$ with
$\rho_n$ as in \eqref{eq:rhon}?

A second question is whether an absolute $C$ satisfies
\[
              p_c(\cH,n)\le C\pE(\cH,n)\log n
\]
for every family of graphs on at most $n\ge2$ vertices. Already for
a star with $d$ leaves the centre belongs to $\binom d2$ copies of
a two-edge path. The bounded-degree estimate on the number of
sources through a vertex in Section~\ref{sec:target} cannot hold
uniformly in $d$. A proof along these lines would have to exploit the
dependence among these occurrences.

\subsection*{Declaration on the use of AI} 
The authors developed this work along with the help of ChatGPT 6 Pro in which the authors directed the process. 

\end{document}